\documentclass[12pt,reqno]{amsart}
\usepackage{mathrsfs}
\usepackage{txfonts}
\usepackage{cite}
\usepackage{amsmath}
\usepackage{amssymb,amsfonts}
\usepackage{amscd}
\usepackage{latexsym,amsthm,arydshln,enumerate,graphicx,verbatim}
\usepackage{chngcntr}
\usepackage{pifont}
\counterwithin{figure}{section}

\usepackage[usenames]{color} 
\usepackage[colorlinks,
            linkcolor=cyan,
            anchorcolor=cyan,
            citecolor=cyan
            ]{hyperref}
\usepackage{tikz}
\usepackage{multirow}
\usepackage{subfigure}
\usepackage{diagbox}

\usetikzlibrary{shapes}
\allowdisplaybreaks
\makeatletter
\@namedef{subjclassname@2020}{\textup{2020} Mathematics Subject Classification}
\makeatother

\makeatletter

\renewcommand\section{\@startsection {section}{1}{\z@}%
                                   {-3.5ex \@plus -1ex \@minus -.2ex}%
                                   {2.3ex \@plus.2ex}%
                                   {\centering\normalfont\bf}}

\numberwithin{equation}{section}

\theoremstyle{plain}
\newtheorem{thm}{Theorem}[section]
\newtheorem{lem}[thm]{Lemma}
\newtheorem{pro}[thm]{Proposition}

\newtheorem{definition}[thm]{Definition}

\newtheorem*{thm*}{Theorem}
\newtheorem*{claim*}{Claim}
\newcommand{\R}{\mathbb R}

\newcommand{\Z}{\mathbb Z}
\newcommand{\N}{\mathbb N}

\newcommand{\cH}{\mathcal H}
\newcommand{\spn}{\operatorname{span}}
\newcommand{\ip}[2]{\left\langle #1,#2\right\rangle}
\newcommand{\diag}{\operatorname{diag}}

\begin{document}

\baselineskip=17pt
\title[Existence of Fourier bases for a class of self-affine measures with four digits]{Existence of Fourier bases for a class of self-affine measures with four digits}
\author{Jing-cheng Liu, Jia-jie Wang$^{*}$}

\address{Key Laboratory of Computing and Stochastic Mathematics (Ministry of Education), School of Mathematics and Statistics, Hunan Normal University, Changsha, Hunan 410081,  P.R. China}
\email{jcliu@hunnu.edu.cn}
\address{Key Laboratory of Computing and Stochastic Mathematics (Ministry of Education), School of Mathematics and Statistics, Hunan Normal University, Changsha, Hunan 410081,  P.R. China}
\email{wjj2021hnsd@163.com}
\date{\today}
\keywords { Spectral measure; Self-affine measure; Orthogonal basis; Fourier transform}
\subjclass[2020]{Primary 28A80; Secondary 42C05, 46C05.}
\thanks{
The research is supported  by the Hunan Provincial Natural Science Foundation, Grant No.2024JJ3023.\\
*Corresponding author}

\begin{abstract}
We study the spectrality of the planar self-affine measure
\(\mu_{M,D}\) generated by the expanding diagonal matrix
\(M=\operatorname{diag}(N_1,N_2)\in M_2(\mathbb Z)\) and the
four-element digit set
\[
    D=\{\textbf{0},\mathbf e_1,\mathbf e_2,d(\mathbf e_1+\mathbf e_2)\},
    \qquad d\in\mathbb Z\setminus\{0,1\},
\]
where \(\mathbf e_1\) and \(\mathbf e_2\) are the standard unit vectors
in \(\mathbb R^2\). 
We completely characterize when \(\mu_{M,D}\) is
spectral. For odd $d$, \(\mu_{M,D}\) is spectral if and only if
both \(N_1\) and \(N_2\) are even. For even $d$, let
\[
    \eta=\max\{k:2^k\mid d\},
    \qquad
    s_i=\max\{k:2^k\mid N_i\},\quad i=1,2.
\]
In this case, $\mu_{M,D}$ is spectral whenever
$\eta+1<\min\{s_1,s_2\}$. If
$\eta+1\geq\min\{s_1,s_2\}$, then $\mu_{M,D}$ is spectral if and only if
\[
    s_1=s_2=:s\geq2, \qquad s\nmid\eta+1,
    \qquad N_1-N_2\in2^{\eta+2}\mathbb Z.
\]
The necessity proof rests on two key ingredients developed in this
paper. 
First, using Radon-Nikodym densities, we characterize the distribution of
the elements of a spectrum across the different layers of the Fourier zero set.
Second, we establish general cardinality estimates, including an upper bound for orthogonal sets determined by finitely many prime-valuation zero layers and an exponential lower bound for the number of matrix-modular equivalence classes of a spectrum. 

\end{abstract}

\maketitle
\section{Introduction}

Let \(\mu\) be a compactly supported Borel probability measure on
\(\mathbb R^q\). We call \(\mu\) a \emph{spectral measure} if there
exists a countable set \(\Lambda\subset\mathbb R^q\) such that
\[
    E(\Lambda)
    :=
    \left\{
        e_\lambda(x)=e^{2\pi i\langle\lambda,x\rangle}
        :\lambda\in\Lambda
    \right\}
\]
forms an orthonormal basis for \(L^2(\mu)\). In this case,
\(\Lambda\) is called a \emph{spectrum} of \(\mu\).
The study of spectral measures has its origins in Fuglede's work
\cite{Fug1974}, in which he conjectured that a measurable set of finite positive Lebesgue measure admits an orthonormal basis of exponential functions if and only if it tiles the ambient space by
translations. Since then, spectral measures have become an important topic in harmonic analysis.

This paper primarily investigates the spectral properties of self-affine measures generated by iterated function systems. Let \( M \in M_q(\mathbb{R}) \) be an expanding matrix and let \( D \subset \mathbb{R}^q \) be a finite digit set. Consider the iterated function system (IFS) \( \{\phi_d\}_{d\in D} \) defined by 
$$
\phi_d(x) = M^{-1}(x + d). 
$$
By Hutchinson's theorem \cite{Hut1981}, there exists a unique probability measure \( \mu_{M,D} \) satisfying
\begin{equation}\label{1.1}
\mu_{M,D} = \frac{1}{\#D} \sum_{d \in D} \mu_{M,D} \circ \phi_d^{-1},
\end{equation}
where \( \#D \) denotes the cardinality of \( D \). This measure is supported on the compact attractor \( T(M,D) \) of the IFS, which is characterized by the set equation 
\[
M T(M,D) = \bigcup_{d \in D} \big( T(M,D) + d \big),
\]
and admits the radix expansion representation:
\begin{equation}\label{1.4}
T(M,D) = \left\{ \sum_{k=1}^\infty M^{-k} d_k : d_k \in D \right\}.
\end{equation}
We refer to \( \mu_{M,D} \) as a \emph{self-affine measure} and \( T(M,D) \) as a \emph{self-affine set}. When \( M \) is a scalar multiple of an orthonormal matrix, these objects are respectively called \emph{self-similar measure} and \emph{self-similar set}.

It is known \cite{He-Lai-Lau2013} that every spectral measure is of pure type: it is either discrete, absolutely continuous, or singularly continuous. The first known
singularly continuous spectral measure was constructed by Jorgensen and
Pedersen \cite{Jor-Ped-1998} in 1998. They proved that the middle-fourth Cantor measure is spectral, with spectrum
\[
    \Lambda=\left\{\sum_{k=0}^{n}4^k l_k:
    l_k\in\{0,1\},\ n\in\mathbb N\right\}.
\]
This example already exhibits several striking features of singular
continuous spectral measures. The spectrum $\Lambda$ is not unique: its
dilates $5\Lambda$ and $17\Lambda$ are also spectra of the same measure \cite{Dut-Han-Sun2009}.
Moreover, the choice of spectrum can affect convergence. The mock Fourier
series associated with $\Lambda$ converges uniformly for every continuous
function on the support of the measure \cite{Strichartz2006}, whereas there exists a
continuous function whose mock Fourier series associated with $17\Lambda$
diverges at $0$ \cite{Dut-Han-Sun2014}. Beyond this particular example, An and Lai \cite{An-Lai2023} proved that certain singular self-affine measures admit spectra with Beurling dimension zero, showing that spectrality can coexist with extremely sparse spectra.

The study of spectrality has since expanded to self-similar and self-affine
measures in different dimensions and for various
digit configurations.
On $\mathbb R$, spectra of Cantor measures have been studied in
\cite{Laba-Wang2002,Dut-Jor2007,Dut-Han-Sun2009,Dai2016}, while Bernoulli convolutions have been investigated in
\cite{Hu-Lau2008,Dai2012,Dai-He-Lau2014}. In $\mathbb R^2$, a central example of a planar self-affine measure is the Sierpinski measure $\mu_{M,D}$ generated by an expanding
matrix $M\in M_2(\mathbb Z)$ and the classical digit set
$D=\{\mathbf 0,\mathbf e_1,\mathbf e_2\}$, where
$\mathbf e_1=(1,0)^{\mathsf T}$ and
$\mathbf e_2=(0,1)^{\mathsf T}$ are the standard unit vectors. More broadly,
spectrality and non-spectrality for three-digit Sierpinski-type measures have
been investigated in \cite{Dai-Fu-Yan2021,Deng2016,Lu-Dong-Liu2022,Wang2020,An-Dong-He2022}. By contrast, four-digit measures remain less well understood. The collinear case was studied in  \cite{Zheng-Chen2023}. In the noncollinear case, one important class consists of digit sets
$\{\mathbf 0,\mathbf v_1,\mathbf v_2,-\mathbf v_1-\mathbf v_2\}$, where
$\mathbf v_1,\mathbf v_2\in\mathbb Z^2$. Infinite orthogonal sets associated
with this class were studied in \cite{Li2014,Su-Liu-Liu2019,Su-Wang-Chen2020}, and its spectrality was
characterized in \cite{Chen-Liu-Wang2024}. The special case
$\mathbf v_1=\mathbf e_1$, $\mathbf v_2=\mathbf e_2$, and
$M=mI_2$ for some $m\in\mathbb R$ with $m>1$ was studied in \cite{Chen-Tang2020,Chen-Yan2021}.
Related interesting work can also be found in \cite{An-Wang2021,Li-Wu2022,Kong-Li-Wang2025,Dut-Hau-Lai2019}.

Given a finite digit set $D\subset\mathbb{R}^q$,  we define its mask polynomial by  
$$m_{D}(x)=\frac{1}{\#D}\sum_{d\in D}e^{-2\pi i\langle d,x\rangle},\quad x\in \mathbb{R}^{q}.$$
For any function $f$, let
 $\mathcal{Z}(f):=\left\{x\in\mathbb{R}^{q}:f(x)=0\right\}$.
The structure of \(\mathcal Z(m_D)\) plays an important role in the
spectral analysis of self-affine measures. For the noncollinear digit sets mentioned above, \(\mathcal Z(m_D)\) is discrete and consists of rational points, which makes its arithmetic structure more accessible. In contrast, for the standard Cantor-dust digit set
$D=\{\textbf{0},\textbf e_1,\textbf e_2,\textbf e_1+\textbf e_2\}$,
the zero set \(\mathcal Z(m_D)\) contains affine lines and hence is not uniformly discrete. This difference in the geometry of the zero set makes the spectral classification of the corresponding self-affine measures substantially more difficult.

Motivated by the preceding work, we aim to characterize the spectrality of the self-affine measure $\mu_{M,D}$ generated by an expanding matrix
\begin{align}\label{1.2}
M=\begin{pmatrix}
   N_{1} & 0 \\
    0& N_{2}
  \end{pmatrix}\in M_2(\mathbb{Z})
\end{align}
 and the four-element digit set
\begin{align}\label{1.3}
D=\left\{\textbf{0},\textbf{e}_1,\textbf{e}_2,d(\textbf{e}_1+\textbf{e}_2)\right\},\quad d\in\mathbb{Z}\setminus\{0,1\}.
\end{align}
Here \(M_2(\mathbb{Z})\) denotes the set of all \(2\times 2\) matrices with integer entries.
The condition $d\neq1$ ensures that $\mathcal{Z}(m_D)$ is uniformly discrete and consists of rational points.

For convenience, we denote 
by $\mathbb{E}$ and $\mathbb{O}$ the even and odd numbers respectively in the rest of this paper. 
Liu, Wu and Zheng \cite{Liu-Wu-Zheng2025} characterized when
$L^2(\mu_{M,D})$ contains infinitely many mutually orthogonal exponentials.
\begin{thm}[\cite{Liu-Wu-Zheng2025}]\label{thm1.2}
Let $\mu_{M,D}$ be a self-affine measure defined by \eqref{1.1}, where the expanding matrix $M$ and the digit set $D$ are denoted by \eqref{1.2} and \eqref{1.3}, respectively. Then the following statements hold.
\begin{enumerate}[(i)]
  \item If $d\in \mathbb{O}$, then $L^2(\mu_{M,D})$ admits an infinite orthogonal family of exponential functions if and only if $N_1N_2\in \mathbb{E}$.
  \item If $d\in \mathbb{E}$, then $L^2(\mu_{M,D})$ admits an infinite orthogonal family of exponential functions if and only if $N_1\in\mathbb{E}$ and $N_2\in\mathbb{E}$.
\end{enumerate}
\end{thm}

We give a complete characterization of the spectrality of the
self-affine measures generated by \eqref{1.2} and \eqref{1.3} in the
following theorem.

\begin{thm}\label{thm1.1}
Let $\mu_{M,D}$ be a self-affine measure defined by \eqref{1.1}, where the expanding matrix $M$ and the digit set $D$ are denoted by \eqref{1.2} and \eqref{1.3}, respectively. 
 Then the following statements hold.
\begin{enumerate}[(i)]
  \item For $d\in \mathbb{O}$, $\mu_{M,D}$ is a spectral measure if and only if both \(N_1\) and \(N_2\) are even.
  \item For $d\in \mathbb{E}$, let $\eta=\max\{ k:2^k\mid d\}$ and $s_i=\max\{k:2^k\mid N_i\}$ for $i=1,2$, then we have the following conclusions.
\begin{enumerate}
  \item [(iia)]If $\eta+1< \min\{s_1,s_2\}$, then $\mu_{M,D}$ is a spectral measure.
  \item [(iib)] If $\eta+1\geq\min\{s_1,s_2\}$, then $\mu_{M,D}$ is a spectral measure if and only if  $s_1=s_2=:s$ with $s\geq2$, $s\nmid\eta+1$ and $N_1-N_2\in 2^{\eta+2}\mathbb{Z}$.
\end{enumerate}  
\end{enumerate}
\end{thm}

The proof of Theorem~\ref{thm1.1} is divided according to the parity of $d$. A key tool in both necessity arguments is
Proposition~\ref{pro1}. It shows that, for a spectrum $\Lambda$
containing the origin, the frequencies belonging exclusively to a given level of the Fourier zero set must be distributed across at least two of its three components. The proof proceeds by contradiction: if this distribution property fails, Radon-Nikodym densities yield a nonzero function in $L^2(\mu_{M,D})$ orthogonal to all exponentials indexed by $\Lambda$, contradicting completeness.

For odd $d$, this distribution property, together with the arithmetic structure of the Fourier zero set, yields the necessity, while sufficiency follows from a Hadamard-triple construction.
For even \(d\), the necessity proof requires additional cardinality estimates. Specifically, we
establish two general cardinality estimates in Section \ref{sec4}: Theorem \ref{thm4.1} gives an upper bound for orthogonal sets determined by finitely many prime-valuation zero layers, while Theorem \ref{thm4.2} gives an exponential lower bound for the number of equivalence classes of a spectrum modulo a associated
matrix lattice. Comparing these bounds yields the remaining necessary condition. For sufficiency, the main difficulty arises when no Hadamard triple is available. 
Inspired by \cite[Theorem 3.3]{Fu-He-Wen2018}, we provide a finite-to-infinite spectral criterion for self-affine measures without assuming a Hadamard triple, stated in Theorem \ref{thm6.2}. We construct a spectrum for finite convolutions and then use the uniqueness of digit expansions to choose a suitable block digit set whose associated
self-affine attractor is disjoint from the Fourier zero set. The
finite-to-infinite criterion then extends these finite-level spectra to a spectrum of the original self-affine measure.

The paper is organized as follows. Section \ref{sec2} collects the notation and preliminary results used throughout the paper. The case of odd \(d\) is settled in Section \ref{sec3}. General cardinality estimates are developed in Section \ref{sec4} and then applied in Section \ref{sec5} to establish the necessary
conditions for even \(d\). The corresponding sufficient conditions are
proved in Section \ref{sec6}, completing the proof of Theorem \ref{thm1.1}.

\section{Preliminaries}\label{sec2}
In this section, we will introduce some preliminary definitions and conclusions related to self-affine measures.
For the self-affine measure $\mu_{M,D}$ generated by $M\in M_{q}(\mathbb{Z})$ and a finite digit set $D\subset\mathbb{Z}^{q}$, its Fourier transform is defined as
$$\hat{\mu}_{M,D}(\xi)=\int_{\mathbb{R}^{q}} e^{-2\pi i\langle\xi,x\rangle}\,d\mu_{M,D}(x), \qquad \xi\in \mathbb{R}^{q}.$$
It is widely known that $\mu_{M,D}$ can be expressed as an infinite convolution of discrete measures
\begin{equation}\label{2.9}
\mu_{M,D}=\delta_{M^{-1}D}\ast\delta_{M^{-2}D}\ast\cdots,
\end{equation}
where $\delta_{E}=\frac{1}{\#E}\sum_{e\in E}\delta_{e}$ ($\delta_{e}$ is the Dirac measure at the point $e\in E$) and the convergence is in a weak sense. By the definitions of $\hat{\mu}_{M,D}$ and $\mu_{M,D}$, for any $\xi\in \mathbb{R}^{q}$ we have
$$\hat{\mu}_{M,D}(\xi)=\prod^{\infty}_{j=1}\hat{\delta}_{M^{-j}D}(\xi)=\prod^{\infty}_{j=1}m_{D}(M^{*-j}\xi),$$
where $M^{*}$ denotes the conjugate transpose of $M$. 
Then it is easy to see that
\begin{equation}\label{2.1}
\mathcal{Z}(\hat{\mu}_{M,D})=\bigcup^{\infty}_{j=1}M^{*j}(\mathcal{Z}(m_{D})).
\end{equation}

Let $\Lambda$ be a countable subset of $\mathbb{R}^q$, then $E_\Lambda$ forms an orthogonal family for $L^2(\mu)$ if and only if $\hat{\mu}(\lambda_1-\lambda_2)=0$ holds for any $\lambda_1\neq\lambda_2\in \Lambda$, i.e.,
$$
 (\Lambda-\Lambda)\setminus\{\textbf{0}\}\subset\mathcal{Z}(\hat{\mu}).
$$
We call $\Lambda$ an \emph{orthogonal set (respectively, spectrum)} of $\mu$ if $E_\Lambda$ forms an orthogonal family (respectively, Fourier basis) for $L^2(\mu)$.
By the translation invariance of spectrality, we may assume without loss of
generality that $\mathbf{0}\in\Lambda$.

\begin{thm}[\cite{Jor-Ped-1998}] \label{2.15}
	Let $\mu$ be a Borel probability measure with compact support on $\mathbb{R}^q$, and let $Q_{\mu,\Lambda}(\cdot)=\sum_{\lambda \in \Lambda} \vert \hat{\mu}(\cdot + \lambda) \vert ^2$ for a countable set $\Lambda \subset \mathbb{R}^q$. Then
	\begin{enumerate}[\rm(i)]
		\item $\Lambda$ is an orthogonal set of $\mu$ if and only if $Q_{\mu,\Lambda}(x) \le 1$ for all $x\in \mathbb{R}^q$;
		\item $\Lambda$ is a spectrum of $\mu$ if and only if $Q_{\mu,\Lambda}(x) \equiv 1$ for all $x\in \mathbb{R}^q$.
	\end{enumerate}
\end{thm}


A useful sufficient condition for the spectrality of a self-affine measure
is given by the notion of a Hadamard triple. In \cite{Dut-Hau-Lai2019}, it was proved that if $(M,D,L)$ is a Hadamard triple, then the associated self-affine measure
$\mu_{M,D}$ is spectral. We recall the definition below.

\begin{definition}[Hadamard triple,\cite{Strichartz2000}]
Let $M\in M_q(\mathbb{Z})$ be an expanding  matrix and $D, L\subset\mathbb{Z}^q$ be two finite digit sets with the same cardinality (i.e., $\#D=\#L$). We say that ($M,D,L$) is a Hadamard triple (or ($M, D$) is an admissible pair) if the matrix
\begin{equation*}
H=\frac{1}{\sqrt{\#D}}\left(e^{2\pi i\langle M^{-1}d,\ell\rangle}\right)_{d\in D,\ell\in L}
\end{equation*}
is unitary, i.e., $H^{*}H=I$, where $H^{*}$ means the transposed conjugate of $H$ and $I$ is the identity matrix.
\end{definition}

The following result provides a convenient equivalent criterion
for checking whether a given triple is a Hadamard triple.

\begin{lem}[\cite{Dut-Hau-Lai2019}]\label{lem2.4}
Let $M\in M_q(\mathbb{Z})$ be an expanding matrix, and let $D,L\subset\mathbb{Z}^q$ be two finite digit sets with the same cardinality. Then $(M,D,L)$ is a Hadamard triple if and only if $m_D(M^{*-1}(l_1-l_2))=0$ for any $l_1\neq l_2\in L$.
\end{lem}

The following result describes the invariance of spectrality under
a similarity transformation.
\begin{lem}[\cite{Dut-Jor2007}]\label{lem4}
Let $M_{1},M_{2}\in M_{q}(\mathbb{R})$ be two expanding matrices, and let $D_{1},D_{2}\subset\mathbb{R}^{q}$ be two finite digit sets with the same cardinality.
If there exists an invertible matrix $Q\in M_{q}(\mathbb{R})$ such that $M_{2}=QM_{1}Q^{-1}$ and $D_{2}=QD_{1}$, then
$\mu_{M_{1},D_{1}}$ is a spectral measure with a spectrum $\Lambda$ if and only if
$\mu_{M_{2},D_{2}}$ is a spectral measure with a spectrum $Q^{*-1}\Lambda$.
\end{lem}

At the end of this section, we present an important property of the  spectrum of $\mu_{M,D}$, which play a key role in proving the main results. Before proceeding with the proof, we first carry out some preparatory work.


Recall the target digit set defined in \eqref{1.3}. By a direct calculation, we obtain $\mathcal{Z}(m_{D})=Z_1\cup Z_2\cup Z_3$, where
\begin{align*}
Z_1&=\left\{\begin{pmatrix}
\frac{2k_{1}+1}{2}\\
\frac{2k_{1}^{'}+1-d(2k_{1}+1)}{2(d-1)}
\end{pmatrix}:k_{1},k_{1}^{'}\in\mathbb{Z}\right\},\\
Z_2&=\left\{\begin{pmatrix}
\frac{2k_{2}+1-d(2k_{2}^{'}+1)}{2(d-1)}\\
\frac{2k_{2}^{'}+1}{2}
\end{pmatrix}:k_{2},k_{2}^{'}\in\mathbb{Z}\right\},\\
Z_3&=\left\{\begin{pmatrix}
\frac{2k_{3}+1+d(2k_{3}^{'}+1)}{4d}\\
\frac{2k_{3}+1-d(2k_{3}^{'}+1)}{4d}
\end{pmatrix}:k_{3},k_{3}^{'}\in\mathbb{Z}\right\}.
\end{align*}
Write $Z^k:=M^{*k}(\mathcal{Z}(m_D))$ and $Z_i^k:=M^{*k}Z_i$ for $i=1,2,3$ and $k\geq 1$. Then by \eqref{2.1} we have 
\begin{align}\label{2.12}
\mathcal{Z}(\hat{\mu}_{M,D})=\bigcup_{k=1}^{\infty}Z^k=\bigcup_{k=1}^{\infty}\left(Z_1^k\cup Z_2^k\cup Z_3^k\right).
\end{align}

We use the following convention. Let $I$ be a finite index set, and suppose
that a probability measure $\mu$ admits a decomposition into positive measures
\begin{equation}\label{eq:RN-convention}
    \mu=\sum_{\alpha\in I}\sigma_\alpha.
\end{equation}
For each $\alpha\in I$, let
$$
    h_\alpha:=\frac{d\sigma_\alpha}{d\mu}
$$
denote the Radon-Nikodym density of $\sigma_\alpha$ with respect to $\mu$.
Since $\sigma_\alpha\leq\mu$, we have $0\leq h_\alpha\leq 1$ for
$\mu$-almost every point, and
$
    \sum_{\alpha\in I}h_\alpha=1
$
$\mu$-almost everywhere. In particular, $h_\alpha\in L^2(\mu)$ for every
$\alpha\in I$.

The following lemma indicates that for any $j\geq 1$, the set $\Lambda\cap \left(Z^j\setminus \bigcup_{k\geq 1,k\neq j}Z^k\right)$ is non-empty and intersects with at least two of the sets $Z^j_1$, $Z^j_2$ and $Z^j_3$.

\begin{pro}\label{pro1}
Let $\mu_{M,D}$ be a self-affine measure defined by \eqref{1.1}, where the expanding matrix $M$ and the digit set $D$ are denoted by \eqref{1.2} and \eqref{1.3}, respectively.
Suppose that $\textbf{0}\in\Lambda$ is a spectrum of $\mu_{M,D}$. Then, for each $j\geq 1$ and every $i_0\in\{1,2,3\}$,
\[
\Lambda\cap \left(Z^j\setminus \bigcup_{k\geq 1,k\neq j}Z^k\right)\not\subset Z^j_{i_0}.
\]
In particular, $\Lambda\cap \left(Z^j\setminus \bigcup_{k\geq 1, k\neq j}Z^k\right)\neq \emptyset$ for each $j\geq 1$.
\end{pro}

\begin{proof}
We proceed by contradiction. Suppose that there exists some $j_0\geq 1$ such  that 
$$\Lambda\cap \left(Z^{j_0}\setminus \bigcup_{k\geq 1,k\neq j_0}Z^k\right)\subset Z^{j_0}_{i_0}$$ for some $i_0\in\{1,2,3\}$. Depending on the choice of $i_0$, we need consider three cases. For brevity, we analyze only the case $i_0=1$ in detail. The analysis for the cases $i_0=2$ and $i_0=3$ is similar.

Fix \(j_0\geq 1\) and set
$\bar\mu_{j_0}:=*_{j\geq1,\,j\neq j_0}^{\infty}\delta_{M^{-j}D}$.
For each \(a\in D\), define the positive measure
\begin{equation}\label{2.10}
    \sigma_{a,j_0}
    :=
    \frac{1}{4}\delta_{M^{-j_0}a}*\overline{\mu}_{j_0}.
\end{equation}
The self-affine convolution identity gives
$
    \mu_{M,D}
    =
    \sum_{a\in D}\sigma_{a,j_0}.
$
According to the convention in \eqref{eq:RN-convention}, let
\begin{equation}\label{2.3}
    h_{a,j_0}
    :=
    \frac{d\sigma_{a,j_0}}{d\mu_{M,D}},
    \qquad a\in D.
\end{equation}
Then $ 0\leq h_{a,j_0}\leq 1$ and 
 $   \sum_{a\in D}h_{a,j_0}=1$ for $\mu_{M,D}\text{-a.e.}$.
We next use these densities to construct a nonzero function orthogonal to $E(\Lambda)$, thereby contradicting the completeness of $E(\Lambda)$ in $L^2(\mu_{M,D})$.

When $i_0=1$, we let 
\begin{equation}\label{2.7}
G_1(x)=h_{\textbf{0},j_0}(x)+h_{\textbf{e}_1,j_0}(x)-h_{\textbf{e}_2,j_0}(x)-h_{d(\textbf{e}_1+\textbf{e}_2),j_0}(x)\in L^{2}(\mu_{M,D}).
\end{equation}
Then for any $\lambda\in \Lambda$, we have
\begin{align*}
\langle G_1, e_{\lambda}\rangle_{L^{2}(\mu_{M,D})}
=\frac{1}{4}\left(1+e^{-2\pi i\langle\lambda, M^{-j_0}\textbf{e}_1\rangle}-e^{-2\pi i\langle\lambda, M^{-j_0}\textbf{e}_2\rangle}-e^{-2\pi i\langle\lambda, M^{-j_0}d(\textbf{e}_1+\textbf{e}_2)\rangle}\right)\prod_{k\neq j_0}m_D(M^{-k}\lambda).
\end{align*}
We next show that $\langle G_1, e_{\lambda}\rangle_{L^{2}(\mu_{M,D})}=0$ for any $\lambda\in \Lambda$. 
If $\lambda\in Z^{j_0}\setminus \bigcup_{k\geq 1,k\neq j_0}Z^k$, then 
$\lambda=M^{j_0}\begin{pmatrix}\frac{\alpha}{2}\\\frac{\beta-d\alpha}{2(d-1)}\end{pmatrix}\in Z^{j_0}_1$
for some $\alpha,\beta\in\mathbb{O}$.
Thus, we have
$$1+e^{-2\pi i\langle\lambda, M^{-j_0}\textbf{e}_1\rangle}=1+e^{-2\pi i\frac{\alpha}{2}}=0$$
and
$$
e^{-2\pi i\langle\lambda, M^{-j_0}\textbf{e}_2\rangle}+e^{-2\pi i\langle\lambda, M^{-j_0}d(\textbf{e}_1+\textbf{e}_2)\rangle}=e^{-2\pi i\frac{\beta-d\alpha}{2(d-1)}}\left(1+e^{-2\pi i\frac{\beta}{2}}\right)=0,
$$
and hence  $\langle G_1, e_{\lambda}\rangle_{L^{2}(\mu_{M,D})}=0$.  If $\lambda\in\bigcup_{k\geq 1, k\neq j_0}Z^k$, then $\prod_{k\neq j_0}m_D(M^{-k}\lambda)=0$ and hence $\langle G_1, e_{\lambda}\rangle_{L^{2}(\mu_{M,D})}=0$. If $\lambda=\textbf{0}$, it is obvious that $\langle G_1, e_{\lambda}\rangle_{L^{2}(\mu_{M,D})}=0$. Therefore, the nonzero function $G_1$ is orthogonal to every element of $E(\Lambda)$.

We finally show that $\lVert G_1\rVert_{L^2(\mu_{M,D})}> 0$. Suppose that $G_1(x) = 0$ for $\mu_{M,D}$-almost every $x$. Then the definition of $G_1(x)$ in \eqref{2.7} forces 
\begin{equation*}
	h_{\textbf{0},j_0}(x)+h_{\textbf{e}_1,j_0}(x) = h_{\textbf{e}_2,j_0}(x)+h_{d(\textbf{e}_1+\textbf{e}_2),j_0}(x), \quad \mu_{M,D}\text{-a.e.}
\end{equation*}
By \eqref{2.10} and \eqref{2.3}, we obtain
\[
    \nu*\bar{\mu}_{j_0}=0,
    \qquad
    \nu:=
    \delta_{\mathbf 0}
    +\delta_{M^{-j_0}\mathbf e_1}
    -\delta_{M^{-j_0}\mathbf e_2}
    -\delta_{M^{-j_0}d(\mathbf e_1+\mathbf e_2)}.
\]
Taking Fourier transforms gives that for any $y=(y_1,y_2)^t \in \mathbb{R}^2$,
\begin{equation} \label{2.8}
	\hat{\bar{\mu}}_{j_0}(y) \hat{\nu}(y) = 0.
\end{equation}
Moreover, since
$
\hat{\bar\mu}_{j_0}(0)=1,
$
the continuity of $\hat{\bar\mu}_{j_0}$ gives an open neighborhood $U$ of the origin such that
\(\hat{\bar\mu}_{j_0}(y)\neq0\) for every $y\in U$. Since the real-analytic
function $\hat{\nu}$ is not identically zero, it cannot vanish on the open set $U$.
Thus there exists $y_0\in U$ such that
$\hat{\bar\mu}_{j_0}(y_0)\hat{\nu}(y_0)\neq0$,
contradicting \eqref{2.8}. Therefore $G_1$ is nonzero in
$L^2(\mu_{M,D})$.
The proof for the case $i_0=1$ is complete.

When $i_0=2$, we let 
$$G_2(x)=h_{\textbf{0},j_0}(x)+h_{\textbf{e}_2,j_0}(x)-h_{\textbf{e}_1,j_0}(x)-h_{d(\textbf{e}_1+\textbf{e}_2),j_0}(x)\in L^{2}(\mu_{M,D}).$$
When $i_0=3$, we let 
$$G_3(x)=h_{\textbf{0},j_0}(x)+h_{d(\textbf{e}_1+\textbf{e}_2),j_0}(x)-h_{\textbf{e}_1,j_0}(x)-h_{\textbf{e}_2,j_0}(x)\in L^{2}(\mu_{M,D}).$$
A discussion similar to the case $i_0=1$ shows that $\langle G_i, e_{\lambda}\rangle_{L^{2}(\mu_{M,D})}=0$ for any $\lambda\in \Lambda$ and $\lVert G_i\rVert_{L^2(\mu_{M,D})}> 0$ for $i=2,3$.  This again contradicts the completeness of $E(\Lambda)$. Therefore, we complete the proof.
\end{proof}

\section{Spectral Characterization for Odd $d$}\label{sec3}

In the case of $d\in\mathbb{O}$, we assume that $d-1=2^{\eta}\gamma$ with $\eta\geq 1$ and $\gamma\in\mathbb{O}$.
At this time, $\mathcal{Z}(m_D)=Z_1\cup Z_2\cup Z_3$, where $Z_i$ $(i=1,2,3)$ can be expressed as
$$
Z_1=\begin{pmatrix}\frac{\mathbb{O}}{2}\\\frac{\mathbb{Z}}{2^{\eta}\gamma}\end{pmatrix},\quad Z_2=\begin{pmatrix}\frac{\mathbb{Z}}{2^{\eta}\gamma}\\\frac{\mathbb{O}}{2}\end{pmatrix},\quad
Z_3=\left\{\begin{pmatrix}\frac{\alpha}{2d}\\\frac{\alpha+d\beta}{2d}\end{pmatrix}:\alpha\in\mathbb{Z},\beta\in\mathbb{O}\right\}.
$$ 
Denote $Z_i^j=M^jZ_i$ for $i=1,2,3$. Then we have $\mathcal{Z}(\hat{\mu}_{M,D})=\bigcup_{j=1}^{\infty}\left(Z_1^j\cup Z_2^j\cup Z_3^j\right)$.


For the spectral characterization when $d$ is an odd number, the proof of sufficiency is relatively easy because there exists a Hadamard triple in this case. We prove the necessity by contradiction, assuming that one of $N_1$ and $N_2$ is an odd number leads to a contradiction. Under this assumption, we first present two lemmas.

\begin{lem}\label{lemma4.1}
Let $\mu_{M,D}$ be a self-affine measure defined by \eqref{1.1}, where the expanding matrix $M$ and the digit set $D$ are denoted by \eqref{1.2} and \eqref{1.3} with $N_1\in\mathbb{E}$ and $N_2,d\in\mathbb{O}$.
If $\Lambda$ is an orthogonal set of $\mu_{M,D}$, then we have
$$\Lambda\cap\left(Z_1^2\setminus R_1\right)=\emptyset \quad {\rm{or}} \quad \Lambda\cap\left(Z_3^2\setminus R_2\right)=\emptyset,$$
where
$R_1=\bigcup_{j\geq 1, j\neq 2}Z_1^j\cup\bigcup_{j=1}^{\infty}\left(Z_2^j\cup Z_3^j\right)$ and $R_2=\bigcup_{j\geq 1, j\neq 2}Z_3^j\cup\bigcup_{j=1}^{\infty}\left(Z_1^j\cup Z_2^j\right)$.


\end{lem}

\begin{proof}
Suppose, on the contrary, that there exist
$$\lambda_1=M^2\begin{pmatrix}\frac{2l_1+1}{2}\\\frac{l_2}{2^{\eta}\gamma}\end{pmatrix}\in \Lambda\cap\left(Z_1^2\setminus R_1\right)$$
and 
$$\lambda_2=M^2\begin{pmatrix}\frac{\alpha_1}{2d}\\\frac{\alpha_1+d\beta_1}{2d}\end{pmatrix}\in \Lambda\cap\left(Z_3^2\setminus R_2\right)$$
such that $\lambda_1-\lambda_2\in \mathcal{Z}(\hat{\mu}_{M,D})$, where $l_1,l_2,\alpha_1\in\mathbb{Z}$ and $\beta_1\in\mathbb{O}$. We obtain a contradiction below by showing that $\lambda_1\in R_1$ or $\lambda_2\in R_2$.

\underline{Case I:} $\lambda_1-\lambda_2\in \cup_{j=1}^{\infty}Z_1^j$. Then there exist $l_1',l_2'\in\mathbb{Z}$ and $j_0\geq 1$ such that
$$M^2\begin{pmatrix}\frac{2l_1+1}{2}\\\frac{l_2}{2^{\eta}\gamma}\end{pmatrix}-M^2\begin{pmatrix}\frac{\alpha_1}{2d}\\\frac{\alpha_1+d\beta_1}{2d}\end{pmatrix}=M^{j_0}\begin{pmatrix}\frac{2l'_1+1}{2}\\\frac{l'_2}{2^{\eta}\gamma}\end{pmatrix}.$$
This forces that $j_0\geq2$ since $N_1\in\mathbb{E}$. Thus, the first coordinate yields that
$$d(2l_1+1)-N_1^{j_0-2}d(2l_1'+1)=\alpha_1,$$
which implies that $d\mid \alpha_1$. Then by $\alpha_1\in\mathbb{Z}$ and $\beta_1\in\mathbb{O}$ we have
$$\lambda_2=M^2\begin{pmatrix}\frac{\alpha_1}{2d}\\\frac{\alpha_1+d\beta_1}{2d}\end{pmatrix} \in Z_1^2\cup Z_2^2\subset R_2.$$

\underline{Case II:} $\lambda_1-\lambda_2\in \cup_{j=1}^{\infty}Z_2^j$. Then there exist $l_1',l_2'\in\mathbb{Z}$ and $j_0\geq 1$ such that
$$M^2\begin{pmatrix}\frac{2l_1+1}{2}\\\frac{l_2}{2^{\eta}\gamma}\end{pmatrix}-M^2\begin{pmatrix}\frac{\alpha_1}{2d}\\\frac{\alpha_1+d\beta_1}{2d}\end{pmatrix}=M^{j_0}\begin{pmatrix}\frac{l'_1}{2^{\eta}\gamma}\\\frac{2l'_2+1}{2}\end{pmatrix}.$$
A direct calculation gives that
\begin{equation}\label{4.21}
2^{\eta-1}\gamma d N_1(2l_1+1)-2^{\eta-1}\gamma N_1\alpha_1=N_1^{j_0-1}l_1'd
\end{equation}
and
\begin{equation}\label{4.20}
N_2l_2d=2^{\eta-1}\gamma\left(N_2^{j_0-1}(2l_2'+1) d+N_2(\alpha_1+d\beta_1)\right).
\end{equation}
When $j_0\geq 2$, it follows from \eqref{4.21} that $d\mid \alpha_1$.  By $\alpha_1\in\mathbb{Z}$ and $\beta_1\in\mathbb{
O}$, one may get 
$$\lambda_2=M^2\begin{pmatrix}\frac{\alpha_1}{2d}\\\frac{\alpha_1+d\beta_1}{2d}\end{pmatrix}\in Z_1^2\cup Z_2^2\subset R_2.$$

When $j_0=1$, from \eqref{4.21} and \eqref{4.20} we can respectively deduce that $d\mid N_1\alpha_1$ and $d\mid N_2\alpha_1$. 
If $\alpha_1\in \mathbb{E}$, by $N_1\in\mathbb{E}$ and $N_2\in\mathbb{O}$ we obtain
$$\lambda_2=M^2\begin{pmatrix}\frac{\alpha_1}{2d}\\\frac{\alpha_1+d\beta_1}{2d}\end{pmatrix}\in M\begin{pmatrix}\mathbb{Z}\\\frac{\mathbb{O}}{2}\end{pmatrix}\subset Z_2^1\subset R_2.$$
If $\alpha_1\in\mathbb{O}$, then \eqref{4.20} also yields that 
 $l_2\in 2^{\eta-1}\mathbb{O}$ and $\gamma\mid N_2l_2$ since $d,\beta_1,N_2\in \mathbb{O}$ and $\gcd(d,\gamma)=1$. Thus, by $N_1\in\mathbb{E}$ we have
$$\lambda_1=M^2\begin{pmatrix}\frac{2l_1+1}{2}\\\frac{l_2}{2^{\eta}\gamma}\end{pmatrix}\in M\begin{pmatrix}\mathbb{Z}\\\frac{\mathbb{O}}{2}\end{pmatrix}\subset Z_2^1\subset R_1.$$

\underline{Case III:} $\lambda_1-\lambda_2\in \cup_{j=1}^{\infty}Z_3^j$. Then there exist $\alpha_2\in\mathbb{Z},\beta_2\in\mathbb{O}$ and $j_0\geq 1$ such that
$$M^2\begin{pmatrix}\frac{2l_1+1}{2}\\\frac{l_2}{2^{\eta}\gamma}\end{pmatrix}-M^2\begin{pmatrix}\frac{\alpha_1}{2d}\\\frac{\alpha_1+d\beta_1}{2d}\end{pmatrix}=M^{j_0}\begin{pmatrix}\frac{\alpha_2}{2d}\\\frac{\alpha_2+d\beta_2}{2d}\end{pmatrix}.$$
A direct calculation gives that
\begin{equation}\label{4.27}
N_1d(2l_1+1)=N_1\alpha_1+N_1^{j_0-1}\alpha_2
\end{equation}
and
\begin{equation}\label{4.28}
N_2l_2d=2^{\eta-1}\gamma\left(N_2(\alpha_1+d\beta_1)+N_2^{j_0-1}(\alpha_2+d\beta_2)\right).
\end{equation}

If $\alpha_1,\alpha_2\in\mathbb{O}$, then \eqref{4.27} and \eqref{4.28} yields that 
 $j_0\geq 3$, $d\mid \left(\alpha_1+N_1^{j_0-2}\alpha_2\right)$ and $d\mid \left(\alpha_1+N_2^{j_0-2}\alpha_2\right)$.
Thus, we obtain
$$\lambda_1=M^2\left(\begin{pmatrix}\frac{\alpha_1}{2d}\\\frac{\alpha_1+d\beta_1}{2d}\end{pmatrix}+M^{j_0-2}\begin{pmatrix}\frac{\alpha_2}{2d}\\\frac{\alpha_2+d\beta_2}{2d}\end{pmatrix}\right)\in Z_3^2\subset R_1$$
since 
$\alpha_1+d\beta_1+N_2^{j_0-2}(\alpha_2+d\beta_2)-(\alpha_1+N_1^{j_0-2}\alpha_2)\in d\mathbb{O}$.

If $\alpha_1\in\mathbb{O},\alpha_2\in \mathbb{E}$ or $\alpha_1\in\mathbb{E},\alpha_2\in \mathbb{O}$, then \eqref{4.28} yields that 
 $l_2\in 2^{\eta-1}\mathbb{O}$ and $\gamma\mid N_2l_2$. Hence we have
$$\lambda_1=M^2\begin{pmatrix}\frac{2l_1+1}{2}\\\frac{l_2}{2^{\eta}\gamma}\end{pmatrix}\in M\begin{pmatrix}\mathbb{Z}\\\frac{\mathbb{O}}{2}\end{pmatrix}\subset Z_2^1\subset R_1.$$

If $\alpha_1\in\mathbb{E}$ and $\alpha_2\in \mathbb{E}$, then \eqref{4.27} and \eqref{4.28} yields that 
 $j_0=1$, $d\mid \left(\alpha_2+N_1\alpha_1\right)$ and
$d\mid \left(N_2\alpha_1+\alpha_2\right)$.
We thus obtain that $d\mid (N_1-N_2)\alpha_1$ and
$$\lambda_2=M^2\begin{pmatrix}\frac{\alpha_1}{2d}\\\frac{\alpha_1+d\beta_1}{2d}\end{pmatrix}=M\begin{pmatrix}\frac{N_1\alpha_1}{2d}\\\frac{N_1\alpha_1+(N_2-N_1)\alpha_1+N_2d\beta_1}{2d}\end{pmatrix}\in Z_3^1\subset R_2$$
by noting that $(N_2-N_1)\alpha_1+N_2d\beta_1\in d\mathbb{O}$. 
\end{proof}

\begin{lem}\label{lemma4.2}
Let $\mu_{M,D}$ be a self-affine measure defined by \eqref{1.1}, where the expanding matrix $M$ and the digit set $D$ are denoted by \eqref{1.2} and \eqref{1.3} with $N_1\in\mathbb{E}$ and $N_2,d\in\mathbb{O}$.
If $\textbf{0}\in\Lambda$ is a spectrum of $\mu_{M,D}$, then we have
$$\Lambda\cap \left(Z_1^{j}\setminus\left(\bigcup_{k\geq1, k\neq j}Z_1^k\cup \bigcup_{k=1}^{\infty}\left( Z_2^k\cup Z_3^k\right)\right)\right)\neq\emptyset$$
and
$$\Lambda\cap \left(Z_3^{j}\setminus\left(\bigcup_{k\geq1, k\neq j}Z_3^k\cup \bigcup_{k=1}^{\infty}\left( Z_1^k\cup Z_2^k\right)\right)\right)\neq\emptyset$$
for any $j\geq 2$.
\end{lem}
\begin{proof}
We prove it by contradiction. Suppose that there exists some $j_0\geq2$ such that 
\begin{equation}\label{5.1}
\Lambda\cap \left(Z_1^{j_0}\setminus\left(\bigcup_{j\geq1, j\neq j_0}Z_1^j\cup \bigcup_{j=1}^{\infty}\left( Z_2^j\cup Z_3^j\right)\right)\right)=\emptyset
\end{equation}
or
\begin{equation}\label{5.2}
\Lambda\cap \left(Z_3^{j_0}\setminus\left(\bigcup_{j\geq1, j\neq j_0}Z_3^j\cup \bigcup_{j=1}^{\infty}\left( Z_1^j\cup Z_2^j\right)\right)\right)=\emptyset.
\end{equation}
Note that $Z_2^j\subset Z_2^1$ for all $j\geq 2$ since $N_1\in \mathbb{E}$ and $N_2\in \mathbb{O}$.
If \eqref{5.1} holds, then
\[
\Lambda\cap\left(Z^{j_0}\setminus\bigcup_{k\geq1,\,k\neq j_0}Z^k\right)
\subset Z_3^{j_0},
\]
which contradicts Proposition~\ref{pro1}. If \eqref{5.2} holds, then the
same intersection is contained in $Z_1^{j_0}$, again contradicting
Proposition~\ref{pro1}. Hence neither \eqref{5.1} nor \eqref{5.2} can hold.

\end{proof}

\begin{thm}
Let $\mu_{M,D}$ be a self-affine measure defined by \eqref{1.1}, where the expanding matrix $M\in M_2(\mathbb{Z})$ and the digit set $D$ are denoted by \eqref{1.2} and \eqref{1.3} with $d\in\mathbb{O}$. Then $\mu_{M,D}$ is a spectral measure if and only if both \(N_1\) and \(N_2\) are even..
\end{thm}
\begin{proof}
We first prove the necessity by a contradiction. Suppose that $0\in\Lambda$ is a spectrum of $\mu_{M,D}$. It is well known that $\Lambda$ is an infinite orthogonal set. By using Theorem 
\ref{thm1.2}, we have $\det(M)=N_1N_2\in \mathbb{E}$. This means that at least one of $N_1$ and $N_2$ is even. For our purpose, we need to show that $N_1$ and $N_2$ are both even. We assume that $N_1\in\mathbb{E}$ and $N_2\in\mathbb{O}$. The other case $N_1\in\mathbb{O}$, $N_2\in\mathbb{E}$ can be shown in a similar way. By using Lemma \ref{lemma4.1}, the orthogonality of $\Lambda$ implies that
$$\Lambda\cap\left(Z_1^2\setminus R_1\right)=\emptyset \quad {\rm{or}} \quad \Lambda\cap\left(Z_3^2\setminus R_2\right)=\emptyset.$$
On the other hand, it follows from Lemma \ref{lemma4.2} that 
$$\Lambda\cap\left(Z_1^2\setminus R_1\right)\neq\emptyset \quad {\rm{and}} \quad \Lambda\cap\left(Z_3^2\setminus R_2\right)\neq\emptyset.$$
Thus, we obtain a contradiction and we conclude  that $N_1,N_2$ are even if $\mu_{M,D}$ is a spectral measure.

Next, we prove the sufficiency by constructing a Hadamard triple. When $d\in 2\mathbb{Z}+1$, it is easy to verify that 
$$\left\{\begin{pmatrix}\frac{1}{2}\\0\end{pmatrix},\begin{pmatrix}0\\\frac{1}{2}\end{pmatrix},\begin{pmatrix}
\frac{1}{2}\\\frac{1}{2}\end{pmatrix}\right\}\subset\mathcal{Z}(m_D).$$
If $N_1,N_2\in\mathbb{E}$, we can write $M=\left[\begin{array}{cc}2a& 0\\0&2b\end{array}\right]$ with $a,b\in\mathbb{Z}$. Then we have
$$L:=M^{*}\left\{\begin{pmatrix}0\\0\end{pmatrix},\begin{pmatrix}\frac{1}{2}\\0\end{pmatrix},\begin{pmatrix}0\\\frac{1}{2}\end{pmatrix},\begin{pmatrix}
\frac{1}{2}\\\frac{1}{2}\end{pmatrix}\right\}=\left\{\begin{pmatrix}0\\0\end{pmatrix},\begin{pmatrix}a\\0\end{pmatrix},\begin{pmatrix}0\\b\end{pmatrix},\begin{pmatrix}
a\\b\end{pmatrix}\right\}\subset\mathbb{Z}^{2}.$$
Thus, $(M, D, L)$ is a Hadamard triple by using Lemma \ref{lem2.4}. It follows from \cite{Dut-Hau-Lai2019} that $\mu_{M,D}$ is a spectral measure. Hence we complete the proof.
\end{proof}

\section{Cardinality Estimates for Orthogonal Sets and
Equivalence Classes}\label{sec4}

This section develops two cardinality estimates: an upper bound for
orthogonal sets associated with finitely many zero layers and a lower
bound for the number of \(R^{*n}\)-equivalence classes of a spectrum.
These estimates will be used later to prove the necessity part of
Theorem \ref{thm1.1} (ii) in the case where \(d\) is even.

\subsection{An upper bound from finitely many zero layers}\label{sec4.1}

The main lemma below extends \cite[Lemma~2.4]{Chen-Liu-Zhou2027} to arbitrary dimensions and arbitrary primes. We include the proof for completeness.

Let $\mu$ be a Borel probability measure on $\mathbb R^q$ with
$q\geq1$. 
For any prime \(p\) and \(n\in\mathbb Z\setminus\{0\}\), let \(v_p(n)\)
denote the greatest integer \(k\ge0\) such that \(p^k\mid n\), and set
\(v_p(0)=+\infty\). 
Fix a prime $p$ and a coordinate index
$j_0\in\{1,\ldots,q\}$, and denote by $x_{j_0}$ the $j_0$-th
coordinate of $x\in\mathbb R^q$.
Let $\{r_i\}_{i=1}^{K}$ be an integer sequence satisfying $r_1>r_2>\cdots>r_K\ge 0$.
For each $i\in\{1,2,\cdots, K\}$, define the zero layers
\begin{equation}\label{2.13}
 \mathcal Z_i
 :=\left\{z\in\mathcal Z(\hat\mu)\cap\mathbb{Z}^q:
 v_p(z_{j_0})=r_i\right\}.
\end{equation}

\begin{thm}\label{thm4.1}
With the notation above, let $\Lambda\subset\R^q$ be an orthogonal set for $\mu$ with $\textbf{0}\in\Lambda$.
Suppose that 
\begin{equation}\label{4.9}
(\Lambda-\Lambda)\setminus\{\textbf{0}\}\subset \bigcup_{i=1}^{K}\mathcal Z_i,
\end{equation} 
where $\mathcal Z_i$ is defined by \eqref{2.13}. For each $i\in\{1,2,\ldots,K\}$, set
$$
 \Lambda_i
 :=\left\{\lambda\in\Lambda\setminus\{\textbf{0}\}:
 v_p(\lambda_{j_0})=r_i\right\}.
$$
Then we have $\#\Lambda_i\leq (p-1)p^{i-1}$ for all $1\leq i\leq K$
and hence $\#\Lambda\leq p^K$.
\end{thm}

\begin{proof}
By the assumptions about $\Lambda_i$ and \eqref{4.9},
$\Lambda$ can be decomposed as
$$\Lambda=\{\textbf{0}\}\cup\Lambda_1\cup\cdots\cup\Lambda_K.$$
We next estimate $\#\Lambda_i$ by induction on $i$.

If $\#\Lambda_1\geq p$, there exists two distinct $\lambda,\lambda'\in\Lambda_1$
such that
$$
 \lambda_{j_0}=p^{r_1}a,
 \qquad
 \lambda'_{j_0}=p^{r_1}a',
 \qquad
 a\equiv a'\not\equiv 0\pmod p.
$$
Then we obtain 
\begin{equation}\label{2.17}
\lambda_{j_0}- \lambda'_{j_0}=p^{r_1}(a-a')\in p^{r_1+1}\Z.
\end{equation}
On the other hand, combining \eqref{2.13}, \eqref{4.9} and the maximality of $r_1$ in the sequence $\{r_i\}_{i=1}^{K}$ gives $v_p(\lambda_{j_0}-\lambda'_{j_0})\leq r_1$.
This contradicts with \eqref{2.17}. Therefore $\#\Lambda_1\leq p-1$.

Let $2\leq i\leq K$. Assume inductively that $\#\Lambda_j\leq (p-1)p^{j-1}$ for all $1\leq j\leq i-1$. We next show  $\#\Lambda_i\leq (p-1)p^{i-1}$ by contradiction. If $\#\Lambda_i\geq(p-1)p^{i-1}+1$,
then the pigeonhole principle guarantees that there exists $\lambda^0,\lambda^1,\ldots,\lambda^{p^{i-1}}\in\Lambda_i$ such that 
\begin{equation}\label{2.18}
 \frac{\lambda^0_{j_0}}{p^{r_i}}
 \equiv\cdots\equiv
 \frac{\lambda^{p^{i-1}}_{j_0}}{p^{r_i}}
 \pmod p.
\end{equation}
Put
$ \Lambda' :=\{\lambda^t-\lambda^0:0\leq t\leq p^{i-1}\}$.
Then $\Lambda'$ is an orthogonal set of $\mu$ with $\#\Lambda'=p^{i-1}+1$.
For any distinct $\lambda^t-\lambda^0,\lambda^{t'}-\lambda^0\in \Lambda'$, it follows from \eqref{2.18} and \eqref{4.9} that
$$
(\lambda^t-\lambda^0)-(\lambda^{t'}-\lambda^0)=\lambda^t-\lambda^{t'}
 \in\bigcup_{j=1}^{i-1}\mathcal Z_j.
$$
Hence the induction hypothesis yields
$$
\#\Lambda'
 \leq1+\sum_{j=1}^{i-1}(p-1)p^{j-1}
 =p^{i-1},
$$
which contradicts with $\#\Lambda'=p^{i-1}+1$.  Therefore, we get
$ \#\Lambda_i\leq(p-1)p^{i-1}$ for each $1\le i\le K$ and
$$ \#\Lambda
 =1+\sum_{i=1}^{K}\#\Lambda_i
 \leq 1+\sum_{i=1}^{K}(p-1)p^{i-1}
 =p^K.
$$
\end{proof}

\subsection{A lower bound for the number of
\(R^{*n}\)-equivalence classes}

The purpose of this subsection is to establish a lower bound on the number of equivalence classes of a spectrum modulo the lattice \(R^{*n}\mathbb Z^q\).
We first introduce the relevant notation.

Let \(R\in M_q(\mathbb Z)\) be nonsingular and
\(\Lambda\subset\mathbb R^q\). For \(n\geq1\) and
\(\lambda\in\Lambda\), define
\begin{equation}\label{4.5}
 [\lambda]_n
 :=\Lambda\cap\bigl(\lambda+R^{*n}\mathbb Z^q\bigr),
 \qquad
 \Lambda/R^{*n}\mathbb Z^q
 :=\{[\lambda]_n:\lambda\in\Lambda\}.
\end{equation}
Thus, for each \(n\geq1\), the family
\(\Lambda/R^{*n}\mathbb Z^q\) forms a partition of
\(\Lambda\), i.e.,
\begin{equation}\label{4.6}
    \Lambda
    =
    \bigcup_{[\lambda]_n\in\Lambda/R^{*n}\mathbb Z^q}
    [\lambda]_n,
\end{equation}
where the sets in the union are pairwise disjoint. Moreover, $[\lambda]_n=[\lambda']_n$ if and only if $\lambda-\lambda'\in R^{*n}\mathbb Z^q$. The elements of $\Lambda/R^{*n}\mathbb Z^q$ are called \textit{\(R^{*n}\)-equivalence classes of \(\Lambda\)}.

We now give conditions under which the number of such classes admits
an exponential lower bound. 
Let \(R\in M_q(\mathbb Z)\) be an expanding matrix, let \(B\subseteq\mathbb Z^q\) be a nonempty
finite digit set, and let \(\mu=\mu_{R,B}\) be the associated
equal-weight self-affine measure. Choose 
$$
    E=\{a_1,\ldots,a_r\}\subseteq B,
    \qquad r\leq \#B,
$$
whose elements are pairwise distinct modulo
\(R\mathbb Z^q\).
 We shall prove that every spectrum \(\Lambda\) of \(\mu\) satisfies
$\#\left(\Lambda/R^{*n}\mathbb Z^q\right)\geq r^n$ for
$ n\geq1$ (Theorem \ref{thm4.2}).

For \(b\in B\), define \(\phi_b(x)=R^{-1}(x+b)\).
For a finite word \(w=(b_1,\ldots,b_n)\in B^n\), write
\[
 \phi_w:=\phi_{b_1}\circ\cdots\circ\phi_{b_n},
 \qquad
 t_w:=\sum_{j=1}^n R^{-j}b_j.
\]
Then \(\phi_w(x)=R^{-n}x+t_w\).
Since the elements of
\(E\) are pairwise distinct modulo \(R\mathbb Z^q\), successive
reduction modulo \(R\mathbb Z^q\) shows that the map $w\longmapsto t_w$
is injective on $E^n$. Consequently, \(\#\{t_w:w\in E^n\}=r^n\).
We next use these \(r^n\) distinct cylinder translations to construct
an \(r^n\)-dimensional subspace of \(L^2(\mu)\).

Let \(\mu:=\mu_{R,B}\) be the equal-weight self-affine probability
measure generated by \(R\) and \(B\). For \(w\in B^n\), define the weighted cylinder measure
$$
\sigma_w:=\frac{1}{(\#B)^n}\mu\circ\phi_w^{-1}.
$$
Then $\mu=\sum_{w\in B^n}\sigma_w$ by \eqref{1.1}.
Applying the convention in \eqref{eq:RN-convention} with
\(I=B^n\), let 
$$h_w:=\frac{d\sigma_w}{d\mu}\in L^2(\mu)$$
denote the Radon-Nikodym density corresponding to
\(\sigma_w\).

\begin{lem}\label{lem3.3}
The family $\{h_w:w\in E^n\}$ is linearly independent in $L^2(\mu)$.  In
particular,
\begin{equation}\label{4.7}
 \cH_n:=\spn\{h_w:w\in E^n\}
 \qquad\text{satisfies}\qquad
 \dim\cH_n=r^n.
\end{equation}
\end{lem}

\begin{proof}
Let \((c_w)_{w\in E^n}\subset\mathbb C\) be a family of complex
coefficients, and suppose that
\[
 \sum_{w\in E^n}c_wh_w(x)=0
 \qquad \mu\text{-a.e.} \quad x\in\mathbb R^q.
\]
We next prove $c_w=0$ for every $w\in E^n$. Substitute $h_w=\frac{d\sigma_w}{d\mu}$ into the above equation gives that $\sum_{w\in E^n}c_w\sigma_w$ is a zero measure. Taking the Fourier transform of this measure yields
\[
\sum_{w\in E^n}c_w\hat{\sigma}_w(\xi)
 =\frac{1}{(\#B)^n}\hat{\mu}\bigl(R^{*-n}\xi\bigr)
 \sum_{w\in E^n}c_we^{-2\pi i\langle t_w,\xi\rangle}=0.
\]
Thus, we obtain
\begin{equation}\label{4.8}
\hat{\mu}\bigl(R^{*-n}\xi\bigr)
 \sum_{w\in E^n}c_we^{-2\pi i\langle t_w,\xi\rangle}=0,
\qquad \xi\in\mathbb R^q.
\end{equation}
Since $\hat\mu(\textbf{0})=1$ and $\hat\mu$ is continuous, there exists an
open neighborhood $U$ of the origin such that
$\hat\mu(R^{*-n}\xi)\neq0$ for all $\xi\in U$.
Combining \eqref{4.8} yields 
$$\sum_{w\in E^n}c_we^{-2\pi i\ip{t_w}{\xi}}=0, \qquad \xi\in U.$$

Since $E^n$ is finite and the vectors $t_w$, $w\in E^n$, are
pairwise distinct, the set
\[
\bigcup_{\substack{w,w'\in E^n\\ w\ne w'}}
\left\{
\xi\in\mathbb{R}^q:
\langle t_w-t_{w'},\xi\rangle=0
\right\}
\]
is a finite union of proper hyperplanes. We may therefore choose
\[
\xi_0\in
U\setminus
\bigcup_{\substack{w,w'\in E^n\\ w\ne w'}}
\left\{
\xi\in\mathbb{R}^q:
\langle t_w-t_{w'},\xi\rangle=0
\right\}.
\]
Let 
$\alpha_w:=\langle t_w,\xi_0\rangle$ for any $w\in E^n$.
Then $\alpha_w\ne\alpha_{w'}$ whenever $w\ne w'$.

Because \(U\) is an open neighborhood of the origin, there is
\(\varepsilon>0\) such that \(\tau\xi_0\in U\) whenever
\(|\tau|<\varepsilon\).  Hence
\[
\sum_{w\in E^n}
c_w e^{-2\pi i\alpha_w\tau}=0,
\qquad |\tau|<\varepsilon.
\]
For $k=0,1,\ldots,r^n-1$, differentiating $k$ times with respect to $\tau$
and then setting $\tau=0$ gives
\[
\sum_{w\in E^n}c_w\alpha_w^k=0, \qquad 0\leq k\leq r^n-1.
\]
Write $E^n=\{w_1,\ldots,w_{r^n}\}$. The above coefficient matrix is the Vandermonde matrix
$(\alpha_{w_j}^k)_{0\leq k\leq r^n-1,\;1\leq j\leq r^n}$, whose determinant is
\[
\prod_{1\le j<\ell\le r^n}
\bigl(\alpha_{w_\ell}-\alpha_{w_j}\bigr)\ne0.
\]
This implies that the coefficient matrix is invertible, and hence
$c_w=0$ for every $w\in E^n$.
Therefore, the family
\(\{h_w:w\in E^n\}\) is linearly independent in \(L^2(\mu)\). Since it forms a basis of \(\mathcal H_n\), we obtain $\dim\mathcal H_n=\#E^n=r^n$.

\end{proof}

We now combine the preceding \(r^n\)-dimensional cylinder space with
the completeness of a spectrum to obtain a lower bound for the number
of level-\(n\) spectral equivalence classes.
\begin{thm}\label{thm4.2}
Under the assumptions of this subsection, if $\Lambda$ is a spectrum of $\mu$, 
then for every $n\geq1$, we have
 $\#\bigl(\Lambda/R^{*n}\Z^q\bigr)\geq r^n$.
\end{thm}

\begin{proof}
Fix $n\geq1$, and let $P_n:L^2(\mu)\to\cH_n$ be the orthogonal
projection, where $\cH_n$ is defined by \eqref{4.7}.
We first show that, for every class
$[\lambda]_n\in\Lambda/R^{*n}\mathbb Z^q$,
\begin{equation}\label{3.19}
 \dim\operatorname{span}
 \{P_ne_{\lambda}:\lambda\in[\lambda]_n\}\leq1.
\end{equation}
It suffices to prove that $P_ne_{\lambda_1}$ and
$P_ne_{\lambda_2}$ are linearly dependent whenever
$\lambda_1,\lambda_2\in[\lambda]_n$.

By using $P_n^*=P_n$ and $P_nh_w=h_w$ for all $h_w\in\cH_n$, we obtain
\begin{equation}\label{3.17}
 \ip{P_ne_\lambda}{h_w}
 =\ip{e_\lambda}{h_w}
 =\alpha_\lambda e^{2\pi i\ip{\lambda}{t_w}},
\end{equation}
where $\alpha_\lambda :=\frac{1}{(\#B)^n}\hat\mu(-R^{*-n}\lambda).$
Let $\lambda_1,\lambda_2\in[\lambda]_n$, then $\lambda_2=\lambda_1+R^{*n}k$ for some $k\in\Z^q$. Combining  $R^nt_w\in\Z^q$ and integer periodicity yields
 \begin{equation}\label{3.18}
e^{2\pi i\ip{\lambda_1}{t_w}}=e^{2\pi i\ip{\lambda_2}{t_w}}.
\end{equation}
If $\alpha_{\lambda_1}=0$, then \eqref{3.17} gives
$\ip{P_ne_{\lambda_1}}{h_w}=0$ for every $w\in E^n$.
Since \(P_ne_{\lambda_1}\in\mathcal H_n\) and
\(\{h_w:w\in E^n\}\) is a basis of \(\mathcal H_n\),
it follows that $P_ne_{\lambda_1}=0$.
The same argument applies if $\alpha_{\lambda_2}=0$. Thus, if either
$\alpha_{\lambda_1}$ or $\alpha_{\lambda_2}$ vanishes, the two projected vectors
are linearly dependent. Suppose now that
$\alpha_{\lambda_1}\alpha_{\lambda_2}\neq0$, and consider
$$
 g_{\lambda_1,\lambda_2}
 :=\alpha_{\lambda_2}P_ne_{\lambda_1}
   -\alpha_{\lambda_1} P_ne_{\lambda_2}\in\cH_n.
$$
Using \eqref{3.17} and
\eqref{3.18}, for every $w\in E^n$ we obtain
$$
 \ip{g_{\lambda_1,\lambda_2}}{h_w}=\alpha_{\lambda_2}\alpha_{\lambda_1}
   e^{2\pi i\ip{\lambda_1}{t_w}}
  -\alpha_{\lambda_1}\alpha_{\lambda_2}
   e^{2\pi i\ip{\lambda_2}{t_w}}
 =0.
$$
By the definition of $\mathcal H_n$, we obtain $g_{\lambda_1,\lambda_2}=0$.
This also implies that $P_ne_{\lambda_1}$ and $P_ne_{\lambda_2}$ are linear dependent and \eqref{3.19} holds.

Write $\mathcal V_n:=\operatorname{span}
\{P_ne_\lambda:\lambda\in\Lambda\}$.
We next show that $\mathcal V_n=\mathcal H_n$. 
If \(\Lambda\) is finite, then \(\operatorname{span}\{e_\lambda:\lambda\in\Lambda\}=L^2(\mu)\), so applying \(P_n\) gives \(\mathcal V_n=P_n(L^2(\mu))=\mathcal H_n\).
Now suppose that \(\Lambda\) is infinite and enumerate it as
\(\Lambda=\{\lambda_k:k\ge1\}\).
The inclusion
\(\mathcal V_n\subseteq\mathcal H_n\) is immediate. For the reverse inclusion, the spectrality of  \(\Lambda\) gives that  every \(f\in\mathcal H_n\subseteq L^2(\mu)\)  has the
norm-convergent expansion
\(f=\sum_{k=1}^{\infty}\langle f,e_{\lambda_k}\rangle e_{\lambda_k}\).
As \(P_nf=f\) and \(\|P_n\|\leq1\),
\begin{align*}
\left\|
f-
\sum_{k=1}^{N}
\langle f,e_{\lambda_k}\rangle P_ne_{\lambda_k}
\right\|_{L^2(\mu)}
&=
\left\|
P_n\left(
f-
\sum_{k=1}^{N}
\langle f,e_{\lambda_k}\rangle e_{\lambda_k}
\right)
\right\|_{L^2(\mu)}
\\
&\leq
\left\|
f-
\sum_{k=1}^{N}
\langle f,e_{\lambda_k}\rangle e_{\lambda_k}
\right\|_{L^2(\mu)}
\longrightarrow0
\qquad (N\to\infty).
\end{align*}
Thus \(f\in\overline{\mathcal V_n}\). Since
\(\mathcal V_n\subseteq\mathcal H_n\) and \(\mathcal H_n\) is
finite-dimensional, \(\mathcal V_n\) is closed. Hence
\(f\in\mathcal V_n\). By the arbitrariness of \(f\in\mathcal H_n\), we have
\(\mathcal H_n\subseteq\mathcal V_n\), and hence
\(\mathcal H_n=\mathcal V_n\).

Using the decomposition into spectral equivalence classes in \eqref{4.5} and \eqref{4.6}, together with
\eqref{3.19}, we obtain
\begin{align*}
r^n
&=\dim\mathcal H_n
 =\dim\mathcal V_n
\\
&=
\dim\left(
\sum_{[\lambda]_n\in\Lambda/R^{*n}\mathbb Z^q}
\operatorname{span}
\{P_ne_{\lambda}:\lambda\in[\lambda]_n\}
\right)
\\
&\leq
\sum_{[\lambda]_n\in\Lambda/R^{*n}\mathbb Z^q}
\dim\operatorname{span}
\{P_ne_{\lambda}:\lambda\in[\lambda]_n\}
\\
&\leq\#\left(\Lambda/R^{*n}\mathbb Z^q\right).
\end{align*}
This completes the proof.
\end{proof}

\section{Necessary Conditions for Even $d$}\label{sec5}
In this section, we establish the necessary conditions for \(\mu_{M,D}\) to be spectral when \(d\) is even and
\(\eta+1\geq\min\{s_1,s_2\}\). We complete the proof of the necessary in Theorem \ref{thm1.1} (iib) by proving Proposition \ref{pro3.2} and Proposition \ref{pro3.3}, respectively.

For the sake of brevity, let us first give some notations.
When $d\in \mathbb{E}$,  write $d=2^{\eta}\gamma$ for $\eta\geq 1$ and $\gamma\in\mathbb{O}$ and $p:=d-1\in\mathbb{O}$. It is easily verified that $\gcd(p,\gamma)=1$. Otherwise, we assume that $g=\left|\gcd(p,\gamma)\right|>1$. Then we set $p=gl_1$ and $\gamma=gl_2$ for $l_1,l_2\in\mathbb{Z}$. We thus get $p=d-1=2^{\eta}\gamma-1$, which gives $g(2^{\eta}l_2-l_1)=1$. This forces that $g=1$, a contradiction. Therefore, $\gcd(p,\gamma)=1$ follows.
At this time, $\mathcal{Z}(m_D)=Z_1\cup Z_2\cup Z_3$, where $Z_i$ $(i=1,2,3)$ can be expressed as
\begin{align}\label{4.4}
Z_1=\begin{pmatrix}\frac{\mathbb{O}}{2}\\\frac{\mathbb{O}}{2p}\end{pmatrix},\quad Z_2=\begin{pmatrix}\frac{\mathbb{O}}{2p}\\\frac{\mathbb{O}}{2}\end{pmatrix},\quad
Z_3=\left\{\begin{pmatrix}\frac{\alpha}{2^{\eta+2}\gamma}\\\frac{\alpha+2^{\eta+1}\beta\gamma}{2^{\eta+2}\gamma}\end{pmatrix}:\alpha,\beta\in\mathbb{O}
\right\}.
\end{align} 

In Subsection \ref{sec5.1}, we first derive Lemmas \ref{lem3.2} and \ref{lem3.2-2} from \eqref{4.4} and Proposition \ref{pro1}, respectively, and then combine them to obtain the two necessary conditions: $s_1=s_2$ and $N_1-N_2\in 2^{\eta+2}\mathbb{Z}$. In Subsection \ref{sec5.2}, the remaining condition \(s\nmid\eta+1\) is proved by contradiction using the cardinality estimates from Section~4.

\subsection{The conditions $s_1=s_2$ and
$N_1-N_2\in 2^{\eta+2}\mathbb{Z}$}\label{sec5.1}

We first establish two restrictions on the distribution of
orthogonal exponentials among the three families of zero sets
in \eqref{4.4}. The first follows from orthogonality and
shows that, for each \(k\geq1\), an orthogonal set of $\mu_{M,D}$ cannot intersect both $Z_1^k\setminus Z_2^k$ and $Z_2^k\setminus Z_1^k$.

\begin{lem}\label{lem3.2}
Let $\mu_{M,D}$ be a self-affine measure defined by \eqref{1.1}, where $M$ and $D$ are denoted by \eqref{1.2} and \eqref{1.3} with $d\in\mathbb{E}$. 
If $\Lambda$ is an infinite orthogonal set of $\mu_{M,D}$, then   we have either $\Lambda\cap\left(Z_1^k\setminus Z_2^k\right)=\emptyset$ or $\Lambda\cap\left(Z_2^k\setminus Z_1^k\right)=\emptyset$ for any integer $k\geq 1$.
\end{lem}

\begin{proof}
Since $\Lambda$ is an infinite orthogonal set of $\mu_{M,D}$, combining $d\in\mathbb{E}$ and Theorem \ref{thm1.2} yields that $N_1,N_2\in\mathbb{E}$.
Suppose that there exist positive integer $k_0\geq 1$ and $a,a',b,b'\in\mathbb{O}$ such that
$$\lambda_1=\begin{pmatrix}\frac{N_1^{k_0}a}{2}\\\frac{N_2^{k_0}a'}{2p}\end{pmatrix}\in\Lambda\cap\left(Z_1^{k_0}\setminus Z_2^{k_0}\right)\quad {\rm{and}}\quad \lambda_2=\begin{pmatrix}\frac{N_1^{k_0}b}{2p}\\\frac{N_2^{k_0}b'}{2}\end{pmatrix}\in\Lambda\cap\left(Z_2^{k_0}\setminus Z_1^{k_0}\right)$$ 
satisfying $\lambda_1-\lambda_2\in \mathcal{Z}(\hat{\mu}_{M,D})=\bigcup_{k=1}^{\infty}\left(Z_1^k\cup Z_2^k\cup Z_3^k\right)$. Therefore, we will discuss three cases below and obtain a contradiction by showing $\lambda_1\in Z_2^{k_0}$ or  $\lambda_2\in Z_1^{k_0}$. Denote $\lambda_{i,j}$ as the $j$-th coordinate of $\lambda_{i}$ for $i,j\in\{1,2\}$. 

\begin{enumerate}[(i)]
  \item If $\lambda_1-\lambda_2\in \cup_{k=1}^{\infty}Z_1^k$, assume that  $\lambda_{1,1}-\lambda_{2,1}=\frac{N_1^{k}c}{2}$ for some $c\in\mathbb{O}$ and positive integer $k\geq 1$. Then a simple calculation gives that $N_1^{k_0}pa-N_1^{k_0}b=N_1^{k}pc$. By $N_1\in\mathbb{E}$ and $a,b,c,p\in\mathbb{O}$, we know $k>k_0$ and $p\mid b$.
Hence we have $\lambda_2\in Z_1^{k_0}$.
  \item If $\lambda_1-\lambda_2\in \cup_{k=1}^{\infty}Z_2^k$, then, by an argument similar to that in the previous case using the second coordinate and $N_2\in\mathbb{E}$, we obtain $\lambda_1\in Z_2^{k_0}$.
  \item If $\lambda_1-\lambda_2\in \cup_{k=1}^{\infty}Z_3^k$, assume that  $\lambda_{1,1}-\lambda_{2,1}=\frac{N_1^{k}c'}{2^{\eta+2}\gamma}$ for some $c'\in\mathbb{O}$ and positive integer $k\geq 1$.
A simple calculation gives that 
$$2^{\eta+1}p\gamma N_1^{k_0} a-2^{\eta+1}\gamma bN_1^{k_0}=N_1^{k}p c,$$
which forces that $k>k_0$ and $p\mid b$ by using $\gamma\in\mathbb{O}$ with $\gcd(p,\gamma)=1$. This implies that $\lambda_2\in Z_1^{k_0}$.
\end{enumerate} 
\end{proof}

The next lemma uses Proposition \ref{pro1} to show that a spectrum must
intersect both \(Z_3^k\) and \(Z_1^k\cup Z_2^k\) for every
\(k\geq1\).

\begin{lem}\label{lem3.2-2}
Let $\mu_{M,D}$ be a self-affine measure defined by \eqref{1.1}, where $M$ and $D$ are denoted by \eqref{1.2} and \eqref{1.3} with $d\in\mathbb{E}$.  Suppose that
$\textbf{0}\in\Lambda$ is a spectrum of $\mu_{M,D}$. Then we have $\Lambda\cap Z_3^k\neq \emptyset$ and $\Lambda\cap \left(Z_1^k\cup Z_2^k\right)\neq \emptyset$ for each $k\geq1$.
\end{lem}

\begin{proof}

Suppose, to the contrary, that there exists \(k_0\geq1\) such that
\[
\Lambda\cap Z_3^{k_0}=\emptyset
\quad\text{or}\quad
\Lambda\cap\bigl(Z_1^{k_0}\cup Z_2^{k_0}\bigr)=\emptyset.
\]
For convenience, we write 
$\Lambda_{k_0}=\Lambda\cap
\left(
Z^{k_0}\setminus
\bigcup_{\substack{j\geq1\\j\neq k_0}}Z^j
\right)$.

If \(\Lambda\cap Z_3^{k_0}=\emptyset\), then
$\Lambda_{k_0}\subseteq Z_1^{k_0}\cup Z_2^{k_0}$.
By Proposition \ref{pro1}, $\Lambda_{k_0}$ is contained in neither
\(Z_1^{k_0}\) nor \(Z_2^{k_0}\). Hence we get
\[
\Lambda\cap\left(Z_1^{k_0}\setminus Z_2^{k_0}\right)
\neq\emptyset
\quad {\rm{and}}\quad
\Lambda\cap\left(Z_2^{k_0}\setminus Z_1^{k_0}\right)
\neq\emptyset,
\]
contradicting Lemma \ref{lem3.2}.

If 
\(\Lambda\cap(Z_1^{k_0}\cup Z_2^{k_0})=\emptyset\), then
$\Lambda_{k_0}\subseteq Z_3^{k_0}$,
which contradicts Proposition \ref{pro1}.
\end{proof}

Combining Lemmas \ref{lem3.2} and \ref{lem3.2-2}, we establish the following two necessary conditions for spectrality.

\begin{pro}\label{pro3.2}
Let $\mu_{M,D}$ be a self-affine measure defined by \eqref{1.1}, where $M$ and $D$ are denoted by \eqref{1.2} and \eqref{1.3} with $d\in\mathbb{E}$. Suppose that \(\eta+1\geq\min\{s_1,s_2\}\) and $\mu_{M,D}$ is a spectral measure. Then $s_1=s_2\ge 1$ and $N_1-N_2\in 2^{\eta+2}\mathbb{Z}$.
\end{pro}

\begin{proof}
Assume that $\textbf{0}\in \Lambda$ is a spectrum of $\mu_{M,D}$. By Theorem \ref{thm1.2}, we obtain $N_1,N_2\in\mathbb{E}$, i.e., $s_1,s_2\geq 1$. We prove this proposition by contradiction. Suppose, to the contrary, that $s_1\neq s_2$. Without loss of generality,  assume  $s_1<s_2$. Then the condition $\eta+1\geq\min\{s_1,s_2\}$ implies that $\eta+1\geq s_1$. 

From Lemma \ref{lem3.2-2}, it follows that $\Lambda\cap Z_3^k\neq \emptyset$ for each $k\geq 1$. Thus, we can find
$$
\lambda_1=M\begin{pmatrix}\frac{\alpha_1}{2^{\eta+2}\gamma}\\\frac{\alpha_1+2^{\eta+1}\beta_1\gamma}{2^{\eta+2}\gamma}\end{pmatrix}\in \Lambda\cap Z_3^1\quad{\rm{and}}\quad\lambda_2=M^2\begin{pmatrix}\frac{\alpha_2}{2^{\eta+2}\gamma}\\\frac{\alpha_2+2^{\eta+1}\beta_2\gamma}{2^{\eta+2}\gamma}\end{pmatrix}\in \Lambda\cap Z_3^2
$$
satisfying $\lambda_1-\lambda_2\in \mathcal{Z}(\hat{\mu}_{M,D})=\bigcup_{k=1}^{\infty}\left(Z_1^k\cup Z_2^k\cup Z_3^k\right)$, where $\alpha_i,\beta_i\in\mathbb{O}$ for $i=1,2$.

If $\lambda_1-\lambda_2\in \cup_{k=1}^{\infty}\left(Z_1^k\cup Z_2^k\right)$, 
then the first coordinate gives that
$$N_1\frac{\alpha_1}{2^{\eta+2}\gamma}-N_1^{2}\frac{\alpha_2}{2^{\eta+2}\gamma}=N_1^{j_1}\frac{c}{2p}$$ for some $j_1\geq 1$ and $c\in\mathbb{O}$. A simple calculation yields that   
$$p(\alpha_1-N_1\alpha_2)=2^{\eta+1}\gamma N_1^{j_1-1}c.$$
Clearly, the above equation cannot hold, since the left-hand side is odd while the right-hand side is not.

If $\lambda_1-\lambda_2\in \cup_{k=1}^{\infty}Z_3^k$, then there exist some $j_2\geq 1$ and $\alpha_3,\beta_3\in\mathbb{O}$ such that
$$\lambda_1-\lambda_2=M^{j_2}\begin{pmatrix}\frac{\alpha_3}{2^{\eta+2}\gamma}\\\frac{\alpha_3+2^{\eta+1}\gamma\beta_3}{2^{\eta+2}\gamma}\end{pmatrix}\in Z_3^{j_2}.$$
A direct calculation then yields
\begin{equation}\label{4.22}
\alpha_1-N_1\alpha_2=N_1^{j_2-1}\alpha_3
\end{equation}
and
\begin{equation}\label{4.23}
(\alpha_1+2^{\eta+1}\gamma\beta_1)-N_2(\alpha_2+2^{\eta+1}\gamma\beta_2)=N_2^{j_2-1}(\alpha_3+2^{\eta+1}\gamma\beta_3).
\end{equation}
From \eqref{4.22} we deduce that $j_2=1$. Substituting this and $N_i=2^{s_i}m_i$ with $m_i\in\mathbb{O}$ for $i=1,2$ into \eqref{4.23} gives
$$2^{\eta+1-s_1}\gamma(\beta_1-\beta_3-2^{s_2}m_2\beta_2)=2^{s_2-s_1}m_2\alpha_2-m_1\alpha_2.$$
Since $\eta+1\geq s_1$, $s_2>s_1$ and $\beta_1,\beta_3,m_1,\alpha_2\in\mathbb{O}$, the above equation cannot hold. Thus we obtain a contradiction, and hence $s_1=s_2$ is necessary.

Finally, we show that $N_1-N_2\in 2^{\eta+2}\mathbb{Z}$. From the preceding analysis, if $\mu_{M,D}$ is spectral, then we have $\lambda_1-\lambda_2\in Z_3^1$ and $s_1=s_2$. Consequently,
$$\lambda_1-\lambda_2=M\begin{pmatrix}
                         \frac{\alpha_1-N_1\alpha_2}{2^{\eta+2}\gamma} \\
                         \frac{\alpha_1+2^{\eta+1}\gamma\beta_1-N_2(\alpha_2+2^{\eta+1}\gamma\beta_2)}{2^{\eta+2}\gamma} 
                       \end{pmatrix}=:M\begin{pmatrix}
                        \xi_1\\\xi_2                        
                       \end{pmatrix}$$
with $\xi_2-\xi_1\in\frac{\mathbb{O}}{2}$. 
Together with $\alpha_2\in\mathbb{O}$, we obtain $N_1-N_2\in 2^{\eta+2}\mathbb{Z}$.
\end{proof}

\subsection{The condition $s\nmid\eta+1$}\label{sec5.2}
In this subsection, we exclude the possibility \(s\mid\eta+1\) by comparing upper and lower bounds for the number of \(M^{*n}\)-equivalence classes of the spectrum of $\mu_{M,D}$.

We first give some notations. Recall that $\mathcal{Z}(m_D)=Z_1\cup Z_2\cup Z_3$ in \eqref{4.4}. Write
\begin{equation}\label{3.6}
 C:=2^{\eta+2}|p\gamma|.
\end{equation}
Then  $C\mathcal{Z}(m_D)\subset\mathbb{Z}^2$ by $\gcd(p,\gamma)=1$. 
Let $\textbf{0}\in\Lambda$ be an orthogonal set of $\mu_{M,D}$.
Combining with  $M\in M_{2}(\mathbb{Z})$ and \eqref{2.12},
the orthogonality of $\Lambda$ gives that 
$$C\Lambda\subset C\mathcal{Z}(\hat{\mu}_{M,D})\cup\{\textbf{0}\}\subset\mathbb{Z}^2.$$ 
Hence $\Lambda$ intersects at most $C^2$ distinct cosets of
$\mathbb Z^2$ in $C^{-1}\mathbb Z^2$. Choose representatives
$\rho_1,\ldots,\rho_L\in C^{-1}\mathbb Z^2$, with $L\leq C^2$,
for all such cosets. Then
\begin{equation}\label{3.9}
    \Lambda
    =
    \bigcup_{\ell=1}^{L}
    \left(\Lambda\cap\bigl(\rho_\ell+\mathbb Z^2\bigr)\right),
\end{equation}
where the cosets \(\rho_\ell+\mathbb Z^2\) are pairwise distinct.
Define
\begin{equation}\label{3.7}
 H=\max_{i=1,2}\ 
 \max_{\substack{q\text{ prime}\\q\mid C,\ q\mid N_i}}
 \left\lceil\frac{v_q(C)}{v_q(|N_i|)}\right\rceil,
\end{equation}
where the maximum over an empty set is defined to be zero.

Applying the estimate for finitely many zero layers from
Subsection \ref{sec4.1}, we obtain the following upper bound for the
number of \(M^{*n}\)-equivalence classes of an orthogonal set.

\begin{lem}\label{lem3.4}
Let $\mu_{M,D}$ be a self-affine measure defined by \eqref{1.1}, where $M$ and $D$ are denoted by \eqref{1.2} and \eqref{1.3} with $d\in\mathbb{E}$. 
Assume $s_1=s_2=:s$ and $s\mid\eta+1$.  If $\textbf{0}\in\Lambda$ is an orthogonal set of $\mu_{M,D}$,
then, for every $n\geq1$,
$$
 \#\bigl(\Lambda/M^{*n}\Z^2\bigr)
 \leq C^2 2^{n+H-1},
$$
where $C$ and $H$ are defined by \eqref{3.6} and \eqref{3.7}.
\end{lem}

\begin{proof}
Fix $n\geq 1$. Since
$M^{*n}\mathbb Z^2\subseteq\mathbb Z^2$, every
$M^{*n}$-equivalence class of $\Lambda$ is contained in a unique
coset $\rho_\ell+\mathbb Z^2$. For each
$\ell\in\{1,\ldots,L\}$, choose one representative from each
$M^{*n}$-equivalence class $[\lambda]_n$ contained in
$\rho_\ell+\mathbb Z^2$, and let $\mathcal R_{\ell,n}$ denote the set
of all chosen representatives. Then
\begin{equation}\label{3.11}
    \#\mathcal R_{\ell,n}
    =
    \#\left\{
        [\lambda]_n\in\Lambda/M^{*n}\mathbb Z^2:
        [\lambda]_n\subseteq\rho_\ell+\mathbb Z^2
    \right\}.
\end{equation}
Fix $\lambda_{\ell,n}^{0}\in\mathcal R_{\ell,n}$ and define
$$
 A_{\ell,n}
 :=
 \mathcal R_{\ell,n}-\lambda_{\ell,n}^{0}
 =
 \left\{
   \lambda-\lambda_{\ell,n}^{0}:
   \lambda\in\mathcal R_{\ell,n}
 \right\}.
$$
Since
$\mathcal R_{\ell,n}
 \subseteq\rho_\ell+\mathbb Z^2$,
we have
\begin{equation}\label{5.6}
 \textbf{0}\in A_{\ell,n}\subseteq\mathbb Z^2\quad
 {\rm{and}}\quad
 \#A_{\ell,n}=\#\mathcal R_{\ell,n}.
\end{equation}

Take distinct $x,y\in A_{\ell,n}$.
Since $A_{\ell,n}$ is an
orthogonal set for $\mu_{M,D}$, there exists some $k\geq1$ such that
\begin{equation}\label{3.8}
 x-y=M^{*k}z,
 \qquad
 z\in \mathcal{Z}(m_D).
\end{equation}
We next prove $k<n+H$. Suppose that $k\geq n+H$. Then the following claim shows that $x-y\in M^{*n}\mathbb{Z}^2$. However, the choice of \(\mathcal R_{\ell,n}\) forces that $ x-y\notin M^{*n}\mathbb Z^2$ for all distinct $x,y\in A_{\ell,n}$. This is a contradiction.

\begin{claim*}
For any $x\neq y\in A_{\ell,n}$, if $x-y\in M^{*k}\mathcal{Z}(m_D)$ with $k\geq n+H$, then $x-y\in M^{*n}\mathbb{Z}^2$.
\end{claim*}
\begin{proof}
Recall that $M=\diag(N_1,N_2)$ and $C\mathcal{Z}(m_D)\subset\mathbb{Z}^2$. Write $x=(x_1,x_2)^{\mathrm T}$ and $y=(y_1,y_2)^{\mathrm T}$, by \eqref{3.8} we have 
$x_i-y_i=\frac{N_i^ka_i}{C}$
with some $a_i\in\mathbb{Z}$ for $i=1,2$.
It is enough to prove, for $i=1,2$, that
\begin{equation}\label{5.5}
 \frac{x_i-y_i}{N_i^n}=\frac{N_i^{k-n}a_i}{C}\in\Z.
\end{equation}
Fix $i$ and a prime $q\mid C$. If $q\nmid N_i$, the fact $x-y\in\mathbb{Z}^2$ yields $v_q(a_i)\geq v_q(C)$. 
If $q\mid N_i$, combining $k-n\geq H$ and \eqref{3.7} yield
$$
 (k-n)v_q(|N_i|)
 \geq H v_q(|N_i|)
 \geq v_q(C).
$$
Hence \eqref{5.5} holds.
\end{proof}

The assumption \(s\mid \eta+1\) yields
\(\eta+1=st\) for some \(t\in\mathbb N^+\). For the above $x,y\in A_{\ell,n}$, by \eqref{4.4} and \eqref{3.8}, we have 
$$
 v_2(x_1-y_1)=v_2(x_2-y_2)=sl-1.
$$
for some $l\in \mathbb{N}^+$. More precisely, $l=k$ if $z\in Z_1\cup Z_2$, while $l=k-t$ if
$z\in Z_3$. In the latter case, $x-y\in\mathbb Z^2$ forces $l\geq1$. 
We thus obtain the uniform bound
$ 1\leq l\leq n+H-1$ in both cases. Note that 
\(\mathbf0\in A_{\ell,n}\) is an orthogonal set for \(\mu_{M,D}\) and
\[
(A_{\ell,n}-A_{\ell,n})\setminus\{\mathbf0\}
\subseteq \bigcup_{i=1}^{n+H-1}\mathcal Z_i,
\]
where
$$ \mathcal Z_i
 :=\left\{z\in\mathcal Z(\hat{\mu}_{M,D})\cap\mathbb{Z}^2:
 v_2(z_1)=s(n+H-i)-1\right\}, \qquad 1\le i\le n+H-1.$$
Combining Theorem \ref{thm4.1} and  \eqref{5.6}  gives
$\#\mathcal R_{\ell,n}=\#A_{\ell,n}\leq2^{n+H-1}$.
Together with \eqref{3.9} and \eqref{3.11}, we obtain
$$ \#\bigl(\Lambda/M^{*n}\Z^2\bigr)=\sum_{\ell=1}^{L}\#\mathcal R_{\ell,n}\leq C^22^{n+H-1}.$$

\end{proof}

We now prove \(s\nmid\eta+1\) by deriving a contradiction between
the upper bound in Lemma \ref{lem3.4} and the lower bound in
Theorem \ref{thm4.2}.

\begin{pro}\label{pro3.3}
Let $\mu_{M,D}$ be a self-affine measure defined by \eqref{1.1}, where $M$ and $D$ are denoted by \eqref{1.2} and \eqref{1.3} with $d\in\mathbb{E}$. Suppose that \(\eta+1\geq\min\{s_1,s_2\}\) and $\mu_{M,D}$ is a spectral measure. 
Then $s\nmid \eta+1$, where $s=s_1=s_2$ and $s\ge2$.
\end{pro}

\begin{proof}
By Proposition  \ref{pro3.2}, it follows that $s_1=s_2=:s$ and $s\ge 1$. Suppose, on the contrary, that $\eta+1=st$ for some $t\in\mathbb{N}^+$. Let $\textbf{0}\in\Lambda$ be a spectrum of $\mu_{M,D}$. 
We will derive a contradiction by discussing $\#\bigl(\Lambda/M^{*n}\Z^2\bigr)$ for every $n\ge 1$.

By Theorem \ref{thm1.2}, \(M\mathbb Z^2\subseteq 2\mathbb Z^2\).
The elements of \(E=\{\textbf{0},\textbf{e}_1,\textbf{e}_2\}\) are pairwise distinct modulo
\(2\mathbb Z^2\), hence also modulo \(M\mathbb Z^2\).
Applying Theorem \ref{thm4.2} with \(R=M\), \(B=D\), and \(r=3\), we obtain
\begin{equation}\label{5.3}
 \#\bigl(\Lambda/M^{*n}\Z^2\bigr)\geq3^n, \qquad n\ge 1.
\end{equation}
On the other hand, Lemma \ref{lem3.4} gives
\begin{equation}\label{5.4}
 \#\bigl(\Lambda/M^{*n}\Z^2\bigr)
 \leq C^2 2^{n+H-1},\qquad n\ge 1.
\end{equation}
Combining \eqref{5.3} and \eqref{5.4}, for every $n\ge 1$,
$$
 \left(\frac32\right)^n\leq C^2 2^{H-1}.
$$
The right-hand side is independent of $n$, whereas the left-hand side tends
to infinity.  This leads to a contradiction, therefore $s\nmid \eta+1$ and $s\ge 2$.
\end{proof}

\section{Sufficient Conditions for Even $d$}\label{sec6}

This section proves the sufficiency in Theorem~\ref{thm1.1} (ii). We divide
the proof according to the relation between $\eta+1$ and
$\min\{s_1,s_2\}$. The first case follows from a Hadamard triple. For the
remaining case, we construct a spectrum of suitable finite convolutions and
then pass to the limiting self-affine measure.

\subsection{The case $\eta+1< \min\{s_1,s_2\}$}
In this range, spectrality follows directly from a Hadamard triple.

\begin{thm}\label{thm3.1}
Let $\mu_{M,D}$ be a self-affine measure defined by \eqref{1.1}, where $M$ and $D$ are denoted by \eqref{1.2} and \eqref{1.3} with $d\in\mathbb{E}$. If $\eta+1< \min\{s_1,s_2\}$, then $\mu_{M,D}$ is a spectral measure.
\end{thm}

\begin{proof}
 Let 
$$L=M\left\{\begin{pmatrix} 0\\ 0 \end{pmatrix},\begin{pmatrix} \frac{1}{2}\\  \frac{1}{2} \end{pmatrix},\begin{pmatrix} \frac{1}{2^{\eta+2}}\\  \frac{1+2^{\eta+1}}{2^{\eta+2}} \end{pmatrix},\begin{pmatrix} \frac{1+2^{\eta+1}}{2^{\eta+2}}\\  \frac{1}{2^{\eta+2}} \end{pmatrix}\right\}.$$
When $\eta+1<\min\{s_1,s_2\}$, it is easy to see $L\subset\mathbb{Z}^2$. Then 
Lemma \ref{lem2.4} gives that ($M,D,L$) is a Hadamard triple. It follows from \cite{Dut-Hau-Lai2019} that $\mu_{M,D}$ is a spectral measure. Thus, we complete the proof.
\end{proof}

\subsection{The case $\eta+1\geq \min\{s_1,s_2\}$}
We begin with a finite-to-infinite completeness criterion for a fixed self-affine measure, following the argument developed for random convolutions in \cite[Theorem 3.3]{Fu-He-Wen2018}. Inspired by their idea, we provide a sufficient condition for the spectrality of self-affine measures beyond the Hadamard-triple setting. It requires only finite-level spectrality and the Fourier-zero-set avoidance condition, while removing the Hadamard-triple assumption.  

Let \(R\in M_q(\mathbb R)\) be an expanding matrix and let
\(B\subset\mathbb R^q\) be a finite set. For $k\geq 1$, define
the $k$-th finite-level measure, the corresponding $k$-level
expansion set, and the union of all finite-level expansion sets,
respectively, by
\[
\begin{aligned}
\mu_k(R,B)&:=\delta_{R^{-1}B}*\delta_{R^{-2}B}*\cdots*
\delta_{R^{-k}B},\\
\Lambda_k(R,B):=B+RB&+\cdots+R^{k-1}B, \qquad
\Lambda(R,B):=\bigcup_{k\geq 1}\Lambda_k(R,B).
\end{aligned}
\]

\begin{thm}\label{thm6.2}
Let $\mu_{R,B}$ be a self-affine measure defined by \eqref{1.1}, where
$R\in M_q(\mathbb R)$ is an expanding matrix and
$B\subset\mathbb R^q$ is a finite set.
Suppose that there exists a finite
set \(L\subset\mathbb R^q\) with \(\mathbf0\in L\) such that
 $\Lambda_k(R^*,L)$ is a spectrum of
$\mu_k(R,B)$ for every $k\geq1$, and
\begin{equation*}
 T(R^*,L)\cap\mathcal Z\bigl(\hat{\mu}_{R,B}\bigr)
 =\emptyset,
\end{equation*}
then $\Lambda(R^*,L)$ is a spectrum of $\mu_{R,B}$, where $T(R^*,L)$ is defined by \eqref{1.4}.
\end{thm}

\begin{proof}
For brevity, write
\[
    \mu:=\mu_{R,B},\qquad
    \mu_k:=\mu_k(R,B),\qquad
    \Lambda_k:=\Lambda_k(R^*,L),\qquad
    \Lambda:=\Lambda(R^*,L).
\]

We first prove that $\Lambda$ is an orthogonal set of $\mu$.
Since $\textbf{0}\in L$, we have $\Lambda_k\subseteq\Lambda_{k+1}$ for any
 $k\geq1$. For any distinct $\lambda,\lambda'\in\Lambda$, there exists $k\geq1$ such that
$\lambda,\lambda'\in\Lambda_k$. The orthogonality of $\Lambda_k$ yields that ${\hat{\mu}}_k(\lambda-\lambda')=0$. Hence we have
\[
    \hat{\mu}(\lambda-\lambda')
    =
    \hat{\mu}_k(\lambda-\lambda')
    \hat{\mu}
    \bigl(R^{*-k}(\lambda-\lambda')\bigr)
    =
    0.
\]
This shows that $\Lambda$ is an orthogonal set of $\mu$.

We next prove completeness. 
Note that $T(R^*,L)$ is compact and $\hat{\mu}$ is continuous. By the assumption
$T(R^*,L)\cap\mathcal Z(\hat{\mu})=\emptyset$,
there exist $\delta>0$ and $\varepsilon>0$ such that
\begin{equation}\label{6.4}
 |\hat{\mu}(x)|^2\geq\varepsilon
\end{equation}
whenever $\operatorname{dist}\bigl(x,T(R^*,L)\bigr)\leq\delta$.
Fix $\xi\in\mathbb R^q$. Since $R$ is expanding, there exists
$k_0\geq1$ such that
$ \|R^{*-k}\xi\|\leq\delta$ for all $k\geq k_0$.
Since $\textbf{0}\in L$, we obtain that for every $\lambda\in\Lambda_k$, $ R^{*-k}\lambda\in T(R^*,L)$.
Consequently,
$$
 \operatorname{dist}
 \bigl(R^{*-k}(\xi+\lambda),T(R^*,L)\bigr)
 \leq
 \|R^{*-k}\xi\|
 \leq\delta.
$$
It follows from \eqref{6.4} that
\[
 \left|
 \hat{\mu}\bigl(R^{*-k}(\xi+\lambda)\bigr)
 \right|^2
 \geq\varepsilon
\]
for all $k\geq k_0$ and $\lambda\in\Lambda_k$. Hence we have
\begin{align}\label{6.5}
    |\hat{\mu}(\xi+\lambda)|^2
    &=
    |\hat{\mu}_k(\xi+\lambda)|^2
    \left|
    \hat{\mu}\bigl(R^{*-k}(\xi+\lambda)\bigr)
    \right|^2 \notag\\
    &\geq
    \varepsilon
    |\hat{\mu}_k(\xi+\lambda)|^2.
\end{align}

For $\lambda\in\Lambda$, 
define
\[
 f_k(\lambda)=
 \begin{cases}
 |\hat{\mu}_k(\xi+\lambda)|^2,&\lambda\in\Lambda_k\\
 0,&\lambda\notin\Lambda_k
 \end{cases}
\quad{\rm{and}} \quad
 f(\lambda)=|\hat\mu(\xi+\lambda)|^2.
\]
Then for every $\lambda\in\Lambda$, $f_k(\lambda)\to f(\lambda)$ as $k$ tends to infinity. Moreover,
\eqref{6.5} gives
$ 0\leq f_k(\lambda)
 \leq
 \varepsilon^{-1}f(\lambda)$ for all sufficiently large $k$.
Orthogonality of $\Lambda$ and Theorem~\ref{2.15}(i) imply
$\sum_{\lambda\in\Lambda}f(\lambda)\leq1$. Thus, by the dominated convergence theorem and the spectrality of
$\Lambda_k$ for $\mu_k$, we obtain
$$
 \sum_{\lambda\in\Lambda}
 |\hat{\mu}(\xi+\lambda)|^2
=
 \lim_{k\to\infty}
 \sum_{\lambda\in\Lambda_k}
 |\hat{\mu}_k(\xi+\lambda)|^2
=1.
$$
Since $\xi\in\mathbb R^q$ was arbitrary,
$Q_{\mu,\Lambda}(\xi)\equiv1$ holds for all $\xi\in\mathbb R^q$.
Therefore, Theorem~\ref{2.15}(ii) implies that $\Lambda$ is a spectrum
of $\mu$.
\end{proof}

We first construct a spectrum for each finite convolution appearing
in Theorem \ref{thm6.2}.
For the remainder of this subsection, let $M$ and $D$ be denoted by \eqref{1.2} and \eqref{1.3} with $d\in\mathbb{E}$, and assume that
\(s=s_1=s_2\ge 2\), \(\eta+1\ge s\), and \(s\nmid(\eta+1)\).
Write \(\eta+1=n_0s+r\) with \(n_0\ge 1\) and \(1\le r\le s-1\),
and \(N_i=2^{s_i}m_i\) with \(m_i\in\mathbb{O}\) for \(i=1,2\).
Let $q_0=2^{sn_0}+n_0$ and
\begin{align}\label{4.10}
\mathscr{C}=\left\{\begin{pmatrix} 0\\ 0 \end{pmatrix},\begin{pmatrix} \frac{m_1^{q_0}}{2}\\  \frac{m_2^{q_0}}{2} \end{pmatrix},\begin{pmatrix} \frac{m_1^{q_0}}{2^{\eta+2}}\\  \frac{m_1^{q_0}+2^{\eta+1}|m_1m_2|^{q_0}}{2^{\eta+2}} \end{pmatrix},\begin{pmatrix} \frac{m_1^{q_0}+2^{\eta+1}m_1^{q_0}}{2^{\eta+2}}\\  \frac{m_1^{q_0}+2^{\eta+1}|m_1m_2|^{q_0}+2^{\eta+1}m_2^{q_0}}{2^{\eta+2}} \end{pmatrix}\right\}.
\end{align}
It is easy to verify that $(\mathscr{C}-\mathscr{C})\setminus \{\textbf{0}\}\subset\mathcal{Z}(m_D)$.

\begin{lem}\label{lem4-4}
Assume that \(N_1-N_2\in 2^{\eta+2}\mathbb Z\).
For every
\(\omega=(\omega_0,\ldots,\omega_{n-1})\in\{-1,1\}^n\) and every \(n\ge 1\), the set
\[
 \Lambda_{n,\omega}(M,M\mathscr C)
 :=\left\{\sum_{j=0}^{n-1}\omega_j M^j M c_j:
           c_j\in\mathscr C,\ 0\le j\le n-1\right\}
\]
is a spectrum of \(\mu_n(M,D)\).
\end{lem}

\begin{proof}
 Write $\mu_n:=\mu_n(M,D)$. Fix $n\geq 1$ and
$\omega\in\{-1,1\}^n$. We first show that
$\Lambda_{n,\omega}(M,M\mathscr C)$ is an orthogonal set in
$L^2(\mu_n)$. Let
\[
\mathbf c=(c_0,\ldots,c_{n-1}),\qquad
\mathbf c'=(c'_0,\ldots,c'_{n-1})
\]
be two distinct words in $\mathscr C^n$, and let $\lambda_{\mathbf c}$ and
$\lambda_{\mathbf c'}$ be the corresponding frequencies in
$\Lambda_{n,\omega}(M,M\mathscr C)$. 
It suffices to prove that
\begin{equation}\label{6.15}
\lambda_{\mathbf c}-\lambda_{\mathbf c'}
\in\mathcal Z(\hat{\mu}_n).
\end{equation}
Once this is established, $\hat{\mu}_n(\textbf{0})=1$ implies that the
corresponding frequencies are pairwise distinct. Since
$\#\mathscr C=4$, there are $4^n$ such frequencies. Hence they
give $4^n$ distinct orthogonal exponentials in $L^2(\mu_n)$. Since
$\mu_n$ is supported on at most $4^n$ points, it follows that
$
\#\Lambda_{n,\omega}(M,M\mathscr C)
=4^n=\dim L^2(\mu_n),
$
and hence $\Lambda_{n,\omega}(M,M\mathscr C)$ is a spectrum of $\mu_n$.

We next prove \eqref{6.15}.
Write 
$\lambda_{\mathbf c}=\sum_{j=0}^{n-1}\omega_jM^jMc_j$ and $\lambda_{\mathbf c'}=\sum_{j=0}^{n-1}\omega_jM^jMc'_j$.
Let 
$$t=\min\{j:c_j\neq c'_j,0\leq j\leq n-1\}.$$ 
Then we have
\begin{equation}\label{3.4}
\lambda_{\mathbf c}-\lambda_{\mathbf c'}=\sum_{j=t}^{n-1}\omega_jM^{j+1}(c_j-c'_j)=M^{t+1}\sum_{j=0}^{n-1-t}M^j\omega_{t+j}(c_{t+j}-c'_{t+j}).
\end{equation}
Write $\mathscr{C}-\mathscr{C}:=\{\textbf{0}\}\cup\mathscr{A}\cup\mathscr{B}$, where
$\mathscr{A}= \left\{\pm\begin{pmatrix} \frac{m_1^{q_0}}{2}\\  \frac{m_2^{q_0}}{2} \end{pmatrix}\right\}$ and
$$\mathscr{B}=\pm \left\{\begin{pmatrix} \frac{m_1^{q_0}}{2^{\eta+2}}\\  \frac{m_1^{q_0}+2^{\eta+1}|m_1m_2|^{q_0}}{2^{\eta+2}} \end{pmatrix},\begin{pmatrix} \frac{m_1^{q_0}+2^{\eta+1}m_1^{q_0}}{2^{\eta+2}}\\  \frac{m_1^{q_0}+2^{\eta+1}|m_1m_2|^{q_0}+2^{\eta+1}m_2^{q_0}}{2^{\eta+2}} \end{pmatrix},\begin{pmatrix} \frac{m_1^{q_0}-2^{\eta+1}m_1^{q_0}}{2^{\eta+2}}\\  \frac{m_1^{q_0}+2^{\eta+1}|m_1m_2|^{q_0}-2^{\eta+1}m_2^{q_0}}{2^{\eta+2}} \end{pmatrix}\right\}.$$
Note that $N_1-N_2\in 2^{\eta+2}\mathbb{Z}$ and $s_1=s_2=s$ yields $m_1-m_2\in 2^{\eta+2-s}\mathbb{Z}$. Since $c_t-c'_t\in \mathscr{A}\cup\mathscr{B}$, we prove $\lambda_{\mathbf c}-\lambda_{\mathbf c'}\in\mathcal{Z}(\hat{\mu}_n)$ in the following two cases.

\underline{Case 1:} $c_t-c'_t\in \mathscr{B}$.

Write
$\omega_{t+j}(c_{t+j}-c'_{t+j})=:\begin{pmatrix} \frac{\alpha_{t+j}}{2^{\eta+2}}\\  \frac{\alpha'_{t+j}}{2^{\eta+2}}\end{pmatrix}$ for all $0\leq j\leq n-1-t$, where $\alpha_{t},\alpha'_{t}\in\mathbb{O}$ with $\alpha_{t}-\alpha'_{t}\in 2^{\eta+1}\mathbb{O}$ and $\alpha_{t+j},\alpha'_{t+j}\in\mathbb{Z}$ with $\alpha_{t+j}-\alpha'_{t+j}\in 2^{\eta+1}\mathbb{Z}$ for $1\leq j\leq n-1-t$. 
By using $s\ge 2$ and \eqref{3.4}, it is easy to see that 
$$\lambda_{\mathbf c}-\lambda_{\mathbf c'}= M^{t+1}\begin{pmatrix} \frac{a}{2^{\eta+2}}\\  \frac{b}{2^{\eta+2}} \end{pmatrix}\in M^{t+1}\begin{pmatrix} \frac{\mathbb{O}}{2^{\eta+2}}\\  \frac{\mathbb{O}}{2^{\eta+2}} \end{pmatrix},$$
where $a=\sum_{j=0}^{n-1-t}(2^sm_1)^{j}\alpha_{t+j}$ and $b=\sum_{j=0}^{n-1-t}(2^sm_2)^{j}\alpha'_{t+j}$.
We next prove 
$$a-b=(\alpha_t-\alpha'_t)+\sum_{j=1}^{n-1-t}2^{sj}\left(m_1^{j}\alpha_{t+j}-m_2^{j}\alpha'_{t+j}\right)\in 2^{\eta+1}\mathbb{O}.$$ 
Since $\alpha_{t}-\alpha'_{t}\in 2^{\eta+1}\mathbb{O}$, we just need show that $\sum_{j=1}^{n-1-t}2^{sj}\left(m_1^{j}\alpha_{t+j}-m_2^{j}\alpha'_{t+j}\right)\in 2^{\eta+2}\mathbb{Z}$.
By using $m_1-m_2\in 2^{\eta+2-s}\mathbb{Z}$ and $\alpha_{t+j}-\alpha'_{t+j}\in 2^{\eta+1}\mathbb{Z}$ for $j\ge 1$, we obtain that 
$$2^{sj}\left(m_1^{j}\alpha_{t+j}-m_2^{j}\alpha'_{t+j}\right)=2^{sj}\left[\left(m_1^{j}-m_2^{j}\right)\alpha_{t+j}+m_2^{j}\left(\alpha_{t+j}-\alpha'_{t+j}\right)\right]\in 2^{\eta+2}\mathbb{Z}$$
for each  $1\leq j\leq n-1-t$.
Therefore, $a-b\in2^{\eta+1}\mathbb{O}$ follows and $\lambda_{\mathbf c}-\lambda_{\mathbf c'}\in \mathcal{Z}(\hat{\mu}_{t+1})\subset \mathcal{Z}(\hat{\mu}_n)$.

\underline{Case 2:} $c_t-c'_t\in \mathscr{A}$.

If $c_i-c'_i\in \mathscr{A}\cup\{\textbf{0}\}$ for all $t+1\leq i\leq n-1$, then by $M\in M_{2}(\mathbb{E})$ and \eqref{3.4} we obtain
$$\lambda_{\mathbf c}-\lambda_{\mathbf c'}\in M^{t+1}\begin{pmatrix} \frac{\mathbb{
O}}{2}\\  \frac{\mathbb{O}}{2} \end{pmatrix}\subset \mathcal{Z}(\hat{\mu}_{t+1})\subset \mathcal{Z}(\hat{\mu}_n).$$

If $c_{i_0}-c'_{i_0}\in \mathscr{B}$ for some $t+1\leq i_0\leq n-1$, for convenience we let 
$$i_0=\min\left\{i:c_i-c'_i\in\mathscr{B}: t+1\leq i\leq n-1\right\}.$$
By the assumption that $c_t-c'_t\in \mathscr{A}$ and $c_i-c'_i\in \mathscr{A}\cup\{\textbf{0}\}$, we write $\omega_{t+j}(c_{t+j}-c'_{t+j})=:\begin{pmatrix} \frac{m_1^q\alpha_{t+j}}{2}\\ \frac{m_2^q\alpha'_{t+j}}{2} \end{pmatrix}$ for all $0\leq j\leq i_0-t-1$, where
$\begin{pmatrix} \alpha_{t+j}\\ \alpha'_{t+j} \end{pmatrix}\in \left\{\begin{pmatrix} 0\\ 0 \end{pmatrix},\pm\begin{pmatrix} 1\\ 1 \end{pmatrix}\right\}$.
Then we have
$$\sum_{j=0}^{i_0-t-1}M^j\omega_{t+j}(c_{t+j}-c'_{t+j})=:\begin{pmatrix} \frac{m_1^{q_0} a_1}{2}\\  \frac{m_2^{q_0} a_2}{2} \end{pmatrix}\in\begin{pmatrix} \frac{\mathbb{O}}{2}\\  \frac{\mathbb{O}}{2} \end{pmatrix},$$
where $a_1=\sum_{j=0}^{i_0-t-1}(2^sm_1)^j\alpha_{t+j}$ and $a_2=\sum_{j=0}^{i_0-t-1}(2^sm_2)^j\alpha'_{t+j}$.
Moreover, since $c_{i_0}-c'_{i_0}\in\mathscr{B}$, it follows from the analysis of Case 1 that
$$\sum_{j=i_0-t}^{n-1-t}M^j\omega_{t+j}(c_{t+j}-c'_{t+j})=:M^{i_0-t}\begin{pmatrix} \frac{\beta_1}{2^{\eta+2}}\\  \frac{\beta_2}{2^{\eta+2}} \end{pmatrix} $$
for some $\beta_1,\beta_2\in\mathbb{O}$ and $\beta_1-\beta_2\in 2^{\eta+1}\mathbb{O}$.
Combining with \eqref{3.4}  yields that
\begin{align*}
\lambda_{\mathbf c}-\lambda_{\mathbf c'}&=M^{t+1}\left(\sum_{j=0}^{i_0-t-1}M^j\omega_{t+j}(c_{t+j}-c'_{t+j})+\sum_{j=i_0-t}^{n-1-t}M^j\omega_{t+j}(c_{t+j}-c'_{t+j})\right)\\
&=M^{t+1}\begin{pmatrix} \frac{2^{\eta+1}m_1^{q_0}a_1+(2^sm_1)^{i_0-t}\beta_1}{2^{\eta+2}}\\ \frac{2^{\eta+1}m_2^{q_0}a_2+(2^sm_2)^{i_0-t}\beta_2}{2^{\eta+2}} \end{pmatrix}.
\end{align*}
Note that $\eta+1=sn_0+r$ with $1\leq r<s$. If $i_0-t> n_0$, then we have
$$\lambda_{\mathbf c}-\lambda_{\mathbf c'}=M^{t+1}\begin{pmatrix} \frac{m_1^{q_0}a_1+ 2^{s\left(i_0-t-n_0\right)-r}m_1^{i_0-t}\beta_1}{2}\\  \frac{m_2^{q_0}a_2+2^{s\left(i_0-t-n_0\right)-r}m_2^{i_0-t}\beta_2}{2} \end{pmatrix}\in M^{t+1}\begin{pmatrix} \frac{\mathbb{O}}{2}\\  \frac{\mathbb{O}}{2} \end{pmatrix}\subset \mathcal{Z}(\hat{\mu}_{t+1})\subset \mathcal{Z}(\hat{\mu}_n).$$
 If $i_0-t\leq n_0$, then we have
$$\lambda_{\mathbf c}-\lambda_{\mathbf c'}=M^{i_0+1}\begin{pmatrix} \frac{2^{\eta+1-s\left(i_0-t\right)}m_1^{q_0-\left(i_0-t\right)}a_1+\beta_1}{2^{\eta+2}}\\ \frac{2^{\eta+1-s\left(i_0-t\right)}m_2^{q_0-\left(i_0-t\right)}a_2+\beta_2}{2^{\eta+2}} \end{pmatrix}:= M^{i_0+1}\begin{pmatrix} \frac{b_1}{2^{\eta+2}}\\ \frac{b_2}{2^{\eta+2}}\end{pmatrix}\in M^{i_0+1}\begin{pmatrix} \frac{\mathbb{O}}{2^{\eta+2}}\\ \frac{\mathbb{O}}{2^{\eta+2}}\end{pmatrix}.$$
In the following, we show $b_1-b_2\in 2^{\eta+1}\mathbb{O}$ and hence $\lambda_{\mathbf c}-\lambda_{\mathbf c'}\in\mathcal{Z}(\hat{\mu}_{i_0+1})\subset \mathcal{Z}(\hat{\mu}_n)$.

Since
$b_1-b_2=2^{\eta+1-s\left(i_0-t\right)}(m_1^{q_0-(i_0-t)}a_1-m_2^{q_0-(i_0-t)}a_2)+\beta_1-\beta_2$
with $\beta_1-\beta_2\in 2^{\eta+1}\mathbb{O}$, we just need show that
\begin{equation}\label{3.5}
m_1^{q_0-(i_0-t)}a_1-m_2^{q_0-(i_0-t)}a_2\in 2^{s(i_0-t)+1}\mathbb{Z}.
\end{equation}
For the case $1\leq i_0-t\leq n_0-1$, it follows from $m_1-m_2\in 2^{\eta+2-s}\mathbb{Z}$ that
$$m_1^{q_0-(i_0-t)+j}\alpha_{t+j}-m_2^{q_0-(i_0-t)+j}\alpha'_{t+j}\in2^{\eta+2-s}\mathbb{Z}$$
for all $0\leq j\leq  i_0-t-1$. Then we have
$$m_1^{q_0-(i_0-t)}a_1-m_2^{q_0-(i_0-t)}a_2=\sum_{j=0}^{i_0-t-1}2^{sj}\left(m_1^{q_0-(i_0-t)+j}\alpha_{t+j}-m_2^{q_0-(i_0-t)+j}\alpha'_{t+j}\right)\in 2^{\eta+2-s}\mathbb{Z}.$$
Since $\eta+2-s=s(n_0-1)+r+1>s(i_0-t)+1$, we thus get \eqref{3.5}.

For the case $i_0-t=n_0$, note that
$$m_1^{q_0-(i_0-t)}a_1-m_2^{q_0-(i_0-t)}a_2=m_1^{q_0-(i_0-t)}\alpha_{t}-m_2^{q_0-(i_0-t)}\alpha'_{t}+\sum_{j=1}^{i_0-t-1}2^{sj}\left(m_1^{q_0-(i_0-t)+j}\alpha_{t+j}-m_2^{q_0-(i_0-t)+j}\alpha'_{t+j}\right).$$
By using $q_0=2^{sn_0}+n_0$, we obtain
$$m_1^{q_0-(i_0-t)}\alpha_{t}-m_2^{q_0-(i_0-t)}\alpha'_{t}=m_1^{q_0-n_0}\alpha_{t}-m_2^{q_0-n_0}\alpha'_{t}\in\left\{\pm\left(m_1^{q_0-n_0}-m_2^{q_0-n_0}\right)\right\}\subset 2^{sn_0+1}\mathbb{Z}.$$
The last inclusion relationship is due to the fact that for any $u\in\mathbb{O}$ and $v\in\mathbb{N}$ there exists some $l_0\in\mathbb{Z}$ such that $u^{2^v}=2^{v+1}l_0+1$.
Moreover, it follows from $m_1-m_2\in 2^{\eta+2-s}\mathbb{Z}$ that
$$2^{sj}\left(m_1^{q_0-(i_0-t)+j}\alpha_{t+j}-m_2^{q_0-(i_0-t)+j}\alpha'_{t+j}\right)\in 2^{\eta+2}\mathbb{Z}\subset 2^{sn_0+1}\mathbb{Z}$$
for all $1\leq j\leq  i_0-t-1$. Therefore,  we get \eqref{3.5} and the proof is completed.

\end{proof}

It remains to choose a block digit set whose associated self-affine
attractor is disjoint from
\(\mathcal Z(\hat{\mu}_{M,D})\).
For this purpose, we first show that digit expansions in
\(T(M,\pm M\mathscr{C})\) are unique and that every point in
\(T(M,\pm M\mathscr{C})\cap\mathcal Z(\hat{\mu}_{M,D})\)
has a nonterminating expansion.

\begin{lem}\label{lem4-1}
Assume that \(N_1-N_2\in 2^{\eta+2}\mathbb Z\).
Then every $x\in T(M,\pm M\mathscr{C})$ has a unique expansion
$$x=\sum_{j=0}^{\infty}M^{-j}c_j, \qquad c_j\in \mathscr{C}\cup(-\mathscr{C}).$$
\end{lem}

\begin{proof}
Suppose that there exist two distinct sequences $\{c_j\}_{j=0}^{\infty}$ and $\{c'_j\}_{j=0}^{\infty}$ with infinite words 
in $\pm \mathscr{C}$ such that 
$$\sum_{j=0}^{\infty}M^{-j}c_j=\sum_{j=0}^{\infty}M^{-j}c'_j.$$
After deleting their common initial digits, assume that $c_0\ne c'_0$, 
and set $d_j:=2^{\eta+2}(c_j-c'_j)$ for all $j\geq 0$. Then
\begin{equation}\label{6.6}
 \sum_{j=0}^{\infty}M^{-j}d_j=0,\qquad d_j\in\mathbb{Z}^2, \quad d_0\neq \textbf{0}.
\end{equation}
For $n\geq 1$, define $R_n:=\sum_{j=0}^{n-1}M^{n-1-j}d_j$. 
Then 
\begin{equation}\label{6.3}
R_1=d_0, \qquad R_{n+1}=MR_n+d_n. 
\end{equation}
Moreover, multiplying \eqref{6.6} by $M^{n-1}$ gives
\begin{equation}\label{6.7}
 R_n=-\sum_{j=0}^{\infty}M^{-j-1}d_{n+j}.
\end{equation}
Denote $R_{n,i}$ as the $i$-th coordinate of $R_n$ for $i\in\{1,2\}$. By \eqref{6.7}, a direct calculation yields
\begin{align}\label{6.8}
 |R_{n,1}|&\le
 \frac{2(2^{\eta+1}+1)|m_1|^{q_0}}{2^s|m_1|-1},
\end{align}
and
\begin{align}\label{6.9}
 |R_{n,2}|&\le
 \frac{2\bigl(2^{\eta+1}|m_2|^{q_0}+|m_1|^{q_0}
 +2^{\eta+1}|m_1m_2|^{q_0}\bigr)}{2^s|m_2|-1}.
\end{align}
Note that the possible absolute values of the first coordinate of 
$d_j$ for all $j\geq 0$ are
\begin{align}\label{6.2}
 |m_1|^{q_0}\{0,1,2,2^{\eta+1}-1,2^{\eta+1},
 2^{\eta+1}+1,2^{\eta+1}+2,2^{\eta+2},2^{\eta+2}+1,2^{\eta+2}+2\}.
\end{align}
Together with $s\nmid\eta+1$ and $R_1=d_0\neq \textbf{0}$, we have $\eta+1\geq 3$ and \eqref{6.8} forces 
\begin{equation}\label{6.10}
 |R_{1,1}|\in\{|m_1|^{q_0},2|m_1|^{q_0}\}.
\end{equation}
For either value in \eqref{6.10}, the corresponding second
coordinate satisfies
\begin{equation}\label{6.11}
 |R_{1,2}|\ge |m_1|^{q_0}(2^{\eta+1}|m_2|^{q_0}-1).
\end{equation}

Next, we combine \eqref{6.8}--\eqref{6.11} to derive a contradiction.
If \(|m_2|\geq3\), or if \(|m_2|=1\) and \(s\geq3\), it can be verified that
$$|m_1|^{q_0}(2^{\eta+1}|m_2|^{q_0}-1)>\frac{2\bigl(2^{\eta+1}|m_2|^{q_0}+|m_1|^{q_0}
 +2^{\eta+1}|m_1m_2|^{q_0}\bigr)}{2^s|m_2|-1},$$
which contradicts \eqref{6.9} and \eqref{6.11}. Since $m_2\in\mathbb{O}$, we also need to consider the case $|m_2|=1$ and $s=2$. In this case, combining with the assumptions $\eta+1=sn_0+r$ for $1\leq r\leq s-1$ and $N_1-N_2\in 2^{\eta+2}\mathbb{Z}$, we have 
\begin{align}\label{6.12}
\eta+1=2n_0+1, \qquad m_1\equiv m_2\pmod{2^\eta}.
\end{align}
Combining \eqref{6.8} and \eqref{6.10}, we can obtain $|m_1|\le2^\eta$; otherwise, we have
\[
 |R_{1,1}|\le
 \frac{2(2^{\eta+1}+1)|m_1|^{q_0}}{4|m_1|-1}<|m_1|^{q_0},
\]
a contradiction. 
Hence $|m_1|\le2^\eta$, and \eqref{6.12} forces
\[
 (m_1,m_2)\in\{(1,1),\ (-1,-1),\ (1-2^\eta,1),\ (2^\eta-1,-1)\}.
\]
For the last two pairs, \eqref{6.9} and
\eqref{6.11} would require
\[
 (2^\eta-1)^{q_0}(2^{\eta+1}-5)-2^{\eta+2}\le0,
\]
whereas the left-hand side is positive for $\eta\ge2$ and $q_0\ge5$.
This is again a contradiction.

It remains to treat $(m_1,m_2)\in\{(1,1),(-1,-1)\}$. If
$(m_1,m_2)=(1,1)$, then by \eqref{6.8} and \eqref{6.9}, we obtain
\begin{equation}\label{6.13}
 |R_{n,1}|\le\frac{2(2^{\eta+1}+1)}3,
 \qquad
 |R_{n,2}|\le\frac{2(2^{\eta+2}+1)}3.
\end{equation}
Together with \eqref{6.2} and \(R_1=d_0\neq\mathbf0\), the above bounds force
$$
R_1\in\left\{\pm\binom1{2^{\eta+1}+1}\right\}. 
$$
Since \(s=2\) and $s\nmid \eta+1$, either  \(2^{\eta+1}\geq32\)
 or \(2^{\eta+1}=8\). 
If $2^{\eta+1}\geq 32$, it follows from \eqref{6.3} and \eqref{6.2} that  $d_1\in\left\{\binom{0}{0},\pm\binom{1}{2^{\eta+1}+1}, \pm\binom{2}{2^{\eta+2}+2}\right\}$. Hence
$$R_2\in\left\{\pm(4+k)\binom{1}{2^{\eta+1}+1}:k\in\{0,\pm 1, \pm 2\}\right\},$$
Consequently, we get
\[
 |R_{2,2}|\geq2(2^{\eta+1}+1)
 >\frac{2(2^{\eta+2}+1)}3,
\]
contradicting \eqref{6.13}. We are left to consider the case \(2^{\eta+1}=8\).
Subject to \eqref{6.13}, a direct inspection of the possible continuations in \eqref{6.3} yields
\[
 R_3\in\left\{\pm\binom{-6}{74}\right\}.
\]
Hence $|R_{3,2}|=74>\frac{34}{3}$, contradicting \eqref{6.13}.

Finally, let $(m_1,m_2)=(-1,-1)$. If ${q_0}$ is odd, 
by \eqref{6.7} we obtain
\begin{equation*}
 |R_{1,1}|\le\frac{2(2^{\eta+1}+1)}3,
 \qquad
 |R_{1,2}|\le\frac{2^{\eta+2}}3.
\end{equation*}
It is easily verified that no nonzero \(R_1\) satisfies both bounds; hence this case is impossible. 
If ${q_0}$ is even, then \(n_0\) is even because
\({q_0}=2^{2n_0}+n_0\). 
Thus, we have $\eta+1\geq 5$ and a contradiction follows by an argument analogous to that in the case $(m_1,m_2)=(1,1)$ and $2^{\eta+1}\geq 32$.
 The expansion is therefore unique.
\end{proof}

\begin{lem}\label{lem4-2}
No point in \(T(M,\pm M\mathscr C)\cap\mathcal Z(\hat{\mu}_{M,D})\)
admits a finite expansion with digits in \(\mathscr C\cup(-\mathscr C)\).
\end{lem}

\begin{proof}
Assume conversely that there exists a $x\in T(M,\pm M\mathscr{C})\cap \mathcal{Z}(\hat{\mu}_{M,D})$ whose expansion is finite, i.e.,
\begin{equation}\label{6.16}
x=\sum_{j=0}^{n}M^{-j}c_j
\end{equation}
for some $n\in \mathbb{N}^+\cup\{0\}$ and some sequence $\{c_j\}_{j=0}^{n}$ with $c_j\in \pm \mathscr{C}$ and $c_n\neq \textbf{0}$. Since $x\in\mathcal{Z}(\hat{\mu}_{M,D})$, there exists some $v\in\mathcal{Z}(m_D)$ and $k\in\mathbb{N}^+$ such that
$x=M^kv$.
Combining with \eqref{6.16} gives
\begin{align*}
M^{k+n}v=c_n+Mc_{n-1}+\cdots+M^nc_0.
\end{align*}
For convenience, we denote $c_{j,1}$ and $v_1$ as the first coordinate of $c_j~(0\leq j\leq n)$ and $v$, respectively.  Multiply both sides of the above equation by $2^{\eta+2}\gamma p$, and then the first coordinate yields that
\begin{equation}\label{4.50}
2^{s(k+n)+\eta+2}m_1^{k+n}\gamma pv_1=2^{\eta+2}\gamma p c_{n,1}+2^{\eta+2}\gamma p\left((2^sm_1)c_{n-1,1}+\cdots+(2^sm_1)^nc_{0,1}\right),
\end{equation}
where the left-hand side of \eqref{4.50} satisfies
    \begin{align}\label{4.26}
 2^{s(k+n)+\eta+2}m_1^{k+n}\gamma pv_1\in\left\{\begin{array}{ll} 2^{s(k+n)+\eta+1}\mathbb{O},& \textup{if} ~~ v\in Z_1\cup Z_2,\\
2^{s(k+n)}\mathbb{O},& \textup{if} ~~v\in Z_3.
   \end{array}\right.
   \end{align}
From the definition of $\mathscr{C}$ in \eqref{4.10}, it follows that either $c_{n,1}\in\frac{\mathbb{O}}{2^{\eta+2}}$ or  $c_{n,1}\in\frac{\mathbb{O}}{2}$. Next, we will discuss it in three cases.

If $c_{n,1}\in\frac{\mathbb{O}}{2^{\eta+2}}$, then the right side of \eqref{4.50} belongs to $\mathbb{O}$ and the left side belongs to $\mathbb{E}$, a contradiction.
If $c_{n,1}\in\frac{\mathbb{O}}{2}$ and $c_{j,1}\in\{0\}\cup\frac{\mathbb{O}}{2}$ for all $0\leq j\leq n-1$, then the right-hand side of \eqref{4.50} belongs to $2^{\eta+1}\mathbb{O}$. Since $s\nmid \eta+1$ and $k+n\geq 1$, this contradicts \eqref{4.26}.
If $c_{n,1}\in\frac{\mathbb{O}}{2}$ and there exists some $0\leq j_0\leq n-1$ such that $c_{j_0,1}\in \frac{\mathbb{O}}{2^{\eta+2}}$, without loss of generality we assume that
$$j_0=\max\left\{j:c_{j,1}\in \frac{\mathbb{O}}{2^{\eta+2}},0\leq j\leq n-1\right\}.$$ 
This implies that $c_{j,1}\in \{0\}\cup\frac{\mathbb{O}}{2}$ for all $j_0+1\leq j< n$ and $c_{n,1}\in\frac{\mathbb{O}}{2}$. Recall that $\eta+1=n_0s+r$ for some $n_0\in\mathbb{N}^+$ and $1\leq r\leq s-1$. A direct calculation using \eqref{4.50} yields some $a_1,a_2\in\mathbb{O}$ such that
\begin{align*}
2^{s(k+n)+\eta+2}m_1^{k+n}\gamma pv_1=2^{\eta+1}a_1+(2^sm_1)^{n-j_0}a_2\in\left\{\begin{array}{ll} 2^{s(n-j_0)}\mathbb{O},& \textup{if} ~~ n\leq j_0+ n_0,\\
2^{\eta+1}\mathbb{O},& \textup{if} ~~n> j_0+n_0.
   \end{array}\right.
\end{align*}
Combining with \eqref{4.26}, $s\nmid \eta+1$ and $k\geq 1$, we also obtain a contradiction.

\end{proof}
The preceding two lemmas allow us to choose the block lengths so that
the associated self-affine attractor avoids the Fourier zero set.
For any positive integers $K$ and $N$, we define
$$S_{K,N}=M\mathscr{C}+M^2\mathscr{C}+\cdots+M^K\mathscr{C}-(M^{K+1}\mathscr{C}+\cdots+M^{K+N}\mathscr{C})$$
and 
$$D_{K,N}=D+MD+\cdots+M^{K+N-1}D.$$
\begin{lem}\label{lem4-3}
Assume that \(N_1-N_2\in 2^{\eta+2}\mathbb Z\).
Then there exist $K_0,N_0\in\N^+$ such that
$T(M^{K_0+N_0},S_{K_0,N_0})\cap\mathcal Z(\hat{\mu}_{M,D})=\emptyset$.
\end{lem}

\begin{proof}
Since $T(M,\pm M\mathscr{C})$ is compact and
$\mathcal Z(\hat{\mu}_{M,D})$ is locally finite, their intersection is
finite. If it is empty, take $K_0=N_0=1$. Otherwise, write
\[
 T(M,\pm M\mathscr{C})\cap\mathcal Z(\hat{\mu}_{M,D})
 =\{x_1,\ldots,x_p\}.
\]
By Lemma \ref{lem4-1}, each $x_i$ has a unique expansion
\[
 x_i=\sum_{j=0}^{\infty}M^{-j}c_{i,j},
 \qquad c_{i,j}\in \mathscr{C}\cup(-\mathscr{C}).
\]
After reordering the points, assume that $x_1,\ldots,x_h$ have
infinitely many nonzero digits in $\mathscr{C}$, whereas
$x_{h+1},\ldots,x_p$ have only finitely many such digits.

For each $1\le i\le h$, choose $N_i\ge1$ such that $c_{i,j}\in \mathscr{C}\setminus\{\textbf{0}\}$ for some $0\le j\le N_i-1$
and set
\[
 N_0=\max_{1\le i\le h}N_i,
 \qquad N_0=1\quad\text{if }h=0.
\]
For $h+1\le i\le p$, by Lemma \ref{lem4-2}, the expansion of $x_i$ has infinitely many nonzero digits in $-\mathscr{C}$. Choose $K_i\ge1$ such that
$c_{i,j}\in(-\mathscr{C})\setminus\{\textbf{0}\}$ for some $N_0\le j\le N_0+K_i-1$
and set
\[
 K_0=\max_{h+1\le i\le p}K_i,
 \qquad K_0=1\quad\text{if }h=p.
\]

Note that every point of $T(M^{K_0+N_0},S_{K_0,N_0})$ has its first $N_0$ digits in $-\mathscr{C}$ and its next $K_0$ digits in $\mathscr{C}$.
For $1\le i\le h$, the expansion of $x_i$ has a nonzero digit in $\mathscr{C}$
among its first $N_0$ digits. For $h+1\le i\le p$, it has a nonzero
digit in $-\mathscr{C}$ among the following $K_0$ digits. Uniqueness therefore
gives $x_i\notin T(M^{K_0+N_0},S_{K_0,N_0})$ for all $1\le i\le p$.
It follows that $T(M^{K_0+N_0},S_{K_0,N_0})\cap\mathcal Z(\hat{\mu}_{M,D})=\emptyset$.
\end{proof}

We are now ready to complete the proof of sufficiency by combining
Lemmas~\ref{lem4-4} and~\ref{lem4-3} with
Theorem~\ref{thm6.2}.
\begin{thm}\label{thm4.5}
Assume that \(N_1-N_2\in 2^{\eta+2}\mathbb Z\), and let \(K_0,N_0\)
be as in Lemma \ref{lem4-3}. Then \(\Lambda(M^{K_0+N_0},S_{K_0,N_0})\)
is a spectrum of \(\mu_{M,D}\).
\end{thm}

\begin{proof}
Under the assumptions \(s=s_1=s_2\ge2\) and \(N_1-N_2\in 2^{\eta+2}\mathbb Z\), it can be verified that every element of $D_{K_0,N_0}$ has a unique representation, and hence
$\#D_{K_0,N_0}=4^{K_0+N_0}$. Then we have
\begin{equation*}
\delta_{M^{-1}D} * \cdots * \delta_{M^{-(K_0+N_0)}D}
=
\frac{1}{4^{K_0+N_0}}
\sum_{a\in D_{K_0,N_0}}
\delta_{M^{-(K_0+N_0)}a}
=
\delta_{M^{-(K_0+N_0)}D_{K_0,N_0}}.
\end{equation*}
Combining this identity with \eqref{2.9},  the uniqueness of the invariant probability measure gives that $\mu_{M,D}=\mu_{M^{K_0+N_0},D_{K_0,N_0}}$. We next prove that $\Lambda(M^{K_0+N_0},S_{K_0,N_0})$ is a spectrum of $\mu_{M^{K_0+N_0},D_{K_0,N_0}}$.
Let 
\[
    \omega
    =
    (\underbrace{1,\ldots,1}_{K_0},
     \underbrace{-1,\ldots,-1}_{N_0}),
\]
and, for \(k\geq1\), let
\[
    \omega^{(k)}
    =
    \underbrace{\omega\omega\cdots\omega}_{k
    \text{ times}}
    \in\{-1,1\}^{k(K_0+N_0)}.
\]
Then the definition of $S_{K_0,N_0}$ gives that 
$ \Lambda_k(M^{K_0+N_0},S_{K_0,N_0})=\Lambda_{k(K_0+N_0),\omega^{(k)}}(M,M\mathscr{C})$.
Hence, by Lemma \ref{lem4-4}, $\Lambda_k(M^{K_0+N_0},S_{K_0,N_0})$ is a spectrum of $\mu_k(M^{K_0+N_0},D_{K_0,N_0})=\mu_{k(K_0+N_0)}(M,D)$.
Moreover, Lemma \ref{lem4-3} gives
$T(M^{K_0+N_0},S_{K_0,N_0})\cap\mathcal Z(\hat{\mu}_{M,D})=\emptyset$.
By using Theorem~\ref{thm6.2}, we conclude that
$\Lambda(M^{K_0+N_0},S_{K_0,N_0})=\bigcup_{k\geq1}\Lambda_k(M^{K_0+N_0},S_{K_0,N_0})$
is a spectrum of $\mu_{M^{K_0+N_0},D_{K_0,N_0}}$.
\end{proof}


\begin{thebibliography}{2}
\bibitem{An-Dong-He2022} L.X. An, X.H. Dong, X.G. He, On spectra and spectral eigenmatrix problems of the planar Sierpinski measures, {\it Indiana Univ. Math. J.}, {\bf71}(2) (2022), 913--952.
    
    
\bibitem{An-Lai2023} L.X. An, C.K. Lai, Arbitrarily sparse spectra for self-affine spectral measures, {\it Anal. Math.}, {\bf49} (2023), 19--42.
    
\bibitem{An-Wang2021} L.X. An, C. Wang, On self-similar spectral measures, {\it J. Funct. Anal.}, {\bf280} (2021), 108821.

\bibitem{Chen-Liu-Wang2024} M.L. Chen, J.C. Liu, Z.Y. Wang, Fourier bases of a class of planar self-affine measures, \textit{Pacific J. Math.}, \textbf{327}(1) (2023), 55--81.

\bibitem{Chen-Liu-Zhou2027} M.L. Chen, J.C. Liu, Y.S. Zhou, Spectrality of planar Moran-Sierpinski type and self-similar measures, \textit{Acta Math. Sci. Ser. B (Engl. Ed.)}, in press.

\bibitem{Chen-Tang2020} S. Chen, M.W. Tang, Spectrality and non-spectrality of planar self-similar measures with four-element digit sets, \textit{Fractals}, {\bf28}(7) (2020), 2050130, 9 pp.

\bibitem{Chen-Yan2021} M.L. Chen, Z.H. Yan, On the spectrality of self-affine measures with four digits on $\mathbb{R}^2$, \textit{Internat. J. Math.}, {\bf32}(1) (2021), Paper No. 2150004, 24 pp.

\bibitem{Dai2016} X.R. Dai, Spectra of Cantor measures, \textit{Math. Ann.}, \textbf{366} (2016), 1621--1647.

\bibitem{Dai2012} X.R. Dai, When does a Bernoulli convolution admit a spectrum?, \textit{Adv. Math.}, \textbf{231} (2012), 1681--1693.

\bibitem{Dai-Fu-Yan2021} X.R. Dai, X.Y. Fu, Z.H. Yan, Spectrality of self-affine Sierpinski-type measures on $\mathbb{R}^2$, \textit{Appl. Comput. Harmon. Anal.}, \textbf{52} (2021), 63--81.

\bibitem{Dai-He-Lau2014} X.R. Dai, X.G. He, K.S. Lau, On spectral $N$-Bernoulli measures, {\it Adv. Math.}, {\bf259} (2014), 511--531.

\bibitem{Deng2016} Q.R. Deng, On the spectra of Sierpinski-type self-affine measures, \textit{J. Funct. Anal.}, \textbf{270} (2016), 4426--4442.


\bibitem{Dut-Hau-Lai2019} D.E. Dutkay, J. Haussermann, C.K. Lai, Hadamard triples generate self-affine spectral measures, {\it \mbox{Trans.} Amer. Math. Soc.}, {\bf 371} (2019), 1439--1481.    

\bibitem{Dut-Han-Sun2009} D.E. Dutkay, D.G. Han, Q.Y. Sun, On the spectra of a Cantor measure, \textit{Adv. Math.}, \textbf{221} (2009), 251--276.

\bibitem{Dut-Han-Sun2014} D.E. Dutkay, D.G. Han, Q.Y. Sun, Divergence of the mock and scrambled Fourier series on fractal measures, \textit{Trans. Amer. Math. Soc.}, \textbf{366} (2014), 2191--2208.

\bibitem{Dut-Jor2007} D.E. Dutkay, P.E.T. Jorgensen, Analysis of orthogonality and of orbits in affine iterated function systems, \textit{Math. Z.}, \textbf{256} (2007), 801--823.

\bibitem{Fug1974} B. Fuglede, Commuting self-adjoint partial differential operators and a group theoretic problem, \textit{J. Funct. Anal.}, \textbf{16} (1974), 101--121.

\bibitem{Fu-He-Wen2018} Y.S. Fu, X.G. He, Z.X. Wen, Spectra of Bernoulli convolutions and random convolutions, \textit{J. Math. Pures Appl.}, \textbf{116} (2018), 105--131.
    
\bibitem{He-Lai-Lau2013} X.G. He, C.K. Lai, K.S. Lau, Exponential spectra in $L^2(\mu)$, \textit{Appl. Comput. Harmon. Anal.}, \textbf{34}(3) (2013), 327--338.

\bibitem{Hu-Lau2008} T.Y. Hu, K.S. Lau, Spectral property of the Bernoulli convolutions, \textit{Adv. Math.}, \textbf{219} (2008), 554--567.

\bibitem{Hut1981} J.E. Hutchinson, Fractals and self-similarity, {\it Indiana Univ. Math. J.}, {\bf30} (1981), 713--747.

\bibitem{Jor-Ped-1998} P.E.T. Jorgensen, S. Pedersen, Dense analytic subspaces in fractal $L^2$-spaces, \textit{J. Anal. Math.}, \textbf{75} (1998), 185--228.   

\bibitem{Kong-Li-Wang2025} D.R. Kong, K. Li, Z.Q. Wang, Rational points in Cantor sets and spectral eigenvalue problem for self-similar spectral measures, \textit{Forum Math.}, \textbf{38}(4) (2026), 1243--1255.
    
\bibitem{Laba-Wang2002} I. {\L}aba, Y. Wang, On spectral Cantor measures, \textit{J. Funct. Anal.}, \textbf{193} (2002), 409--420.

\bibitem{Li-Wu2022}J.J. Li, Z.Y. Wu, On spectral structure and spectral
eigenvalue problems for a class of self similar spectral measure with product form, \textit{Nonlinearity}, \textbf{35} (2022), 3095--3117. 

\bibitem{Li2014}J.L. Li, Analysis of $\mu_{M,D}$-orthogonal exponentials for the planar four-element digit sets, \textit{Math. Nachr.}, \textbf{287}(2-3) (2014), 297--312.  

 
\bibitem{Liu-Wu-Zheng2025} J.C. Liu, D. Wu, J. Zheng, Matrices over finite fields applied in exponential orthogonal family, {\it Banach J. Math. Anal.}, \textbf{19}(3) (2025), Paper No. 44, 32 pp.
    

\bibitem{Lu-Dong-Liu2022} Z.Y. Lu, X.H. Dong, Z.S. Liu, Spectrality of Sierpinski-type self-affine measures, \textit{J. Funct. Anal.}, \textbf{282} (2022), 109310.
    
\bibitem{Strichartz2000} R. Strichartz, Mock Fourier series and transforms associated with certain Cantor measures, \textit{J. Anal. Math.}, \textbf{81} (2000), 209--238.

\bibitem{Strichartz2006} R. Strichartz, Convergence of mock Fourier series, \textit{J. Anal. Math.}, \textbf{99} (2006), 333--353.    
    
\bibitem{Su-Liu-Liu2019} J. Su, Y. Liu, J.C. Liu, Non-spectrality of the planar self-affine measures with four-element digit sets, \textit{Fractals}, \textbf{27}(7) (2019), 1950115, 7 pp.

\bibitem{Su-Wang-Chen2020} J. Su, Z.Y. Wang, M.L. Chen, Orthogonal exponential functions of the planar self-affine measures with four digits, \textit{Fractals}, \textbf{28}(1) (2020), 2050016, 9 pp.


\bibitem{Wang2020} Z.M. Wang, On the spectra of a class of self-affine measures on $\mathbb{R}^2$, \textit{J. Funct. Anal.}, \textbf{279} (2020), 108685.

\bibitem{Zheng-Chen2023} J. Zheng, M.L. Chen, Some results on planar self-affine measures with collinear digit sets, \textit{Complex Anal. Oper. Theory}, \textbf{17}(8) (2023), Paper No.123, 18 pp.
    
\end{thebibliography}
\end{document}